\documentclass{amsart}
\usepackage[english]{babel}

\usepackage[letterpaper,top=2cm,bottom=2cm,left=3cm,right=3cm,marginparwidth=1.75cm]{geometry}

\usepackage{amsmath,amsthm}
\usepackage{graphicx}
\usepackage{subcaption}
\usepackage{mathtools}
\usepackage[colorlinks=true, allcolors=blue]{hyperref}
\usepackage{mathrsfs}
\usepackage{amsfonts}
\usepackage{amssymb}
\usepackage{enumitem}
\usepackage{xcolor}
\usepackage{stmaryrd}

\theoremstyle{definition}
\newtheorem{definition}{Definition}[section]
\newtheorem{lemma}[definition]{Lemma}
\newtheorem{theorem}[definition]{Theorem}
\newtheorem{corollary}[definition]{Corollary}
\newtheorem{proposition}[definition]{Proposition}
\newtheorem{example}[definition]{Example}
\newtheorem{remark}[definition]{Remark}
\newtheorem{conjecture}[definition]{Conjecture}

\usepackage{indentfirst}

\newcommand{\doi}[1]{\href{https://doi.org/#1}{\nolinkurl{doi:#1}}}

\renewcommand{\Re}{\mathrm{Re}}

\newcommand{\Def}{\coloneqq}

\newcommand{\R}{\mathbb{R}}
\newcommand{\C}{\mathbb{C}}

\newcommand{\N}{\mathbb{N}} 

\newcommand{\Z}{\mathbb{Z}}

\newcommand{\abs}[1]{\left| {#1} \right|}
\newcommand{\sgn}{\operatorname{sgn}}
\newcommand{\ord}{\operatorname{ord}}

\newcommand{\Disk}{\mathbb D}

\title{A Proof of a Conjecture by Loewner and Titus for Real Homogeneous Binary Forms}
\date{}

\begin{document}
\allowdisplaybreaks
%\texorpdfstring

\author{Hristo Sendov}
\address{Department of Statistical and Actuarial Sciences \\
Department of Mathematics \\
Western University \\
1151 Richmond Str. \\
London, ON, N6A 5B7 Canada}
%\curraddr{}
\email{hsendov@uwo.ca}

\author{Ao Shen}
\address{Department of Mathematics \\
Western University \\
1151 Richmond Str. \\
London, ON, N6A 5B7 Canada}
%\curraddr{}
\email{ashen33@uwo.ca}
%\thanks{}

%\ead{hsendov@uwo.ca}
\thanks{The first author was partially supported by the Natural Sciences and Engineering Research Council (NSERC) of Canada. (Grant number RGPIN-2026-06961.)}

\begin{abstract}
For $\beta_1, \ldots, \beta_d \in \C$ with $\abs{\beta_j} < 1$, we consider the differential operator
$$
\mathcal{B} \Def \prod_{j=1}^d (\partial_z + \beta_j \partial_{\overline{z}}).
$$
We show that for every real homogeneous polynomial $U$ on $\R^2$ of degree $n \geq 2d - 1$, such that $\mathcal{B}U$ is nonzero on the unit circle, we have
\begin{equation}
\label{2026-12-09-mainineq}
    \operatorname{ind} (\mathcal{B}U) \geq b(U)-d,
\end{equation}
where ind is the index of the function at the origin and $b(U)$ is the number of real linear factors of $U$, counted with multiplicities. When $\beta_j = 0$ for all $j$, Loewner conjectured that the inequality 
$$
\operatorname{ind} \big(\partial^d_z U\big) \geq -d
$$
holds for all analytic functions $U$ on $\R^2$. In \cite{AndoUmehara2026} it was shown that the latter inequality fails for $C^\infty$ functions. We show that in the case of homogeneous polynomials on $\R^2$ the stronger inequality \eqref{2026-12-09-mainineq} holds.
\end{abstract}



\maketitle

%************************************************************************************************************************
\section{Introduction}
%************************************************************************************************************************
Let $(x,y)$ denote the Cartesian coordinates in $\R^2$ and identify $\C$ as $\R^2$ by $z = x + iy$. In this way, a function on an open set $\Omega \subseteq \C$ is considered \textit{analytic} if it has power series expansion at every point in $\Omega$. A function from an open set $\Omega \subseteq \R^2$ to $\R^2$ is considered \textit{holomorphic} if it is analytic and satisfies the Cauchy-Riemann equations. We work in both Cartesian and polar coordinates in $\R^2$, related by the standard relationships $x = r \cos \theta$ and $y = r \sin \theta$. Let $\Disk=\{z \in\C:|z|<1\}$ and $\partial \Disk$ denote the open unit disk and the unit circle respectively. Recall the operators 
$$
\partial_z := (\partial_x - i\partial_y)/2 \mbox{ and } \partial_{\overline{z}} := (\partial_x + i\partial_y)/2.
$$ 

Let $U$ be a real-valued real analytic function defined near the origin of $\R^2$, and let $d \geq 1$. The complex valued function $\partial_{\overline z}^d U$ can be regarded as a vector field on a neighborhood of $0$ in $\R^2\cong\C$. If it has an isolated zero at $0$, its \textit{index} at $0$, denoted by $\operatorname{ind} (\partial_{\overline z}^d U)$, is the winding number of the closed curve $\theta\mapsto(\partial_{\overline z}^d U)(re^{i\theta})$, $0\leq\theta\leq2\pi$, for any sufficiently small $r>0$. The index does not depend on the choice of $r$, as long as it is small enough, see Section~\ref{subsection-Winding numbers of closed curves}. The following conjecture is due to C.~Loewner (around 1950). The statement below is recorded by Titus \cite{Titus1973}.

\begin{conjecture}[Loewner]
    \label{2026-11-26-conj-Loewner}
    Let $U$ be a real-valued real analytic function, defined near the origin of $\R^2$. If $\partial_{\overline z}^d U$ has an isolated zero at $0$, then
    \begin{equation*}
        \operatorname{ind} (\partial_{\overline z}^d U) \leq d.
    \end{equation*}
\end{conjecture}
Since $U$ is real-valued, taking conjugation to $\partial_{\overline z}^d U$ and applying Lemma~\ref{2026-11-26-lem-windrules}~(\ref{2026-11-26-lem-windrules-item1}), the above inequality is equivalent to 
\begin{equation*}
    \operatorname{ind} (\partial_{z}^d U) \geq -d.
\end{equation*}

It is shown recently in \cite{AndoUmehara2026} that Conjecture~\ref{2026-11-26-conj-Loewner} is false if we assume $U$ is smooth.  In the same paper \cite[Remark 12.2]{Titus1973}, Titus also mentioned a strengthening of Conjecture~\ref{2026-11-26-conj-Loewner}.

\begin{conjecture}
    \label{2026-11-26-conj-Loewner-mixed}
    Let $U$ be a real-valued real analytic function, defined near the origin of $\R^2$. For $1 \leq j \leq d$, let $\alpha_j, \beta_j \in \C$ be such that $\alpha_j \bar \alpha_j - \beta_j \bar \beta_j > 0$. Then
    \begin{equation*}
        \operatorname{ind} \Big( \prod_{j=1}^d (\alpha_j \partial_z + \beta_j \partial_{\Bar{z}} ) U \Big) \geq -d,
    \end{equation*}
    provided that the expression in the parenthesis has an isolated zero at $0$.
\end{conjecture}
The assumption $\alpha_j \bar \alpha_j - \beta_j \bar \beta_j > 0$ implies that $\alpha_j \neq 0$ and $\abs{\beta_j/\alpha_j} < 1$. Thus factoring out $\alpha_j$, for all $j$, and using Lemma~\ref{2026-11-26-lem-windrules}\eqref{2026-11-26-lem-windrules-item1}, shows that Conjecture~\ref{2026-11-26-conj-Loewner-mixed} is equivalent to
\begin{equation*}
   \operatorname{ind} \Big( \prod_{j=1}^d (\partial_z + \beta_j \partial_{\overline{z}}) U \Big) \geq -d, \,\,\, \text{$\beta_j \in \Disk$ for all $j$}. 
\end{equation*}
Define the operator 
\begin{align}
\label{2026-12-04-B}
    \mathcal{B} \Def \prod_{j=1}^d (\partial_z + \beta_j \partial_{\overline{z}}), \,\,\, \mbox{ where $\beta_j \in \Disk$ for all $j$}.
\end{align}

If $U$ is a homogeneous polynomial of degree $n$, then for all $r \in \C \setminus \{ 0 \}$, we have
\begin{equation*}
    r^n (\partial_zU)(x, y) = \partial_z U(rx, ry) = r (\partial_z U)(rx, ry).
\end{equation*}
Hence $\partial_z U(rx, ry) = r^{n-1} (\partial_z U)(x,y)$, showing that $\partial_z U(x,y)$ is a homogeneous polynomial of degree $n-1$. Similarly, $\partial_{\bar z} U(x,y)$ and  $(\partial_z + \beta_j \partial_{\overline{z}}) U(x,y)$ are homogeneous polynomial of degree $n-1$. By induction, it follows that $\mathcal{B}U(x,y)$ is a homogeneous polynomial of degree $n-d$, so it has a zero at origin. It follows that $\mathcal{B}U(x,y)$ has an isolated zero at origin if and only if $\mathcal{B}U(x,y)$ has no zeros on $\R^2 \setminus \{ 0 \}$.

In this paper we prove a special case of Conjecture~\ref{2026-11-26-conj-Loewner-mixed}, when $U$ is a real homogeneous polynomial.

\begin{theorem}
    \label{2026-12-09-thm1}
    Let $U$ be a real homogeneous polynomial on $\R^2$ of degree $n$. If $\mathcal{B}U$ has no zero on $\R^2 \setminus \{ 0 \}$, then
    \begin{equation*}
        \operatorname{ind} (\mathcal{B}U) \geq -d.
    \end{equation*}
\end{theorem}

When $n \geq 2d-1$, we have a stronger result.
\begin{theorem}
    \label{MAIN THEOREM}
    Let $U$ be a real homogeneous polynomial on $\R^2$ of degree $n \geq 2d-1$. If $\mathcal{B}U$ has no zero on $\R^2 \setminus \{ 0 \}$, then
    \begin{equation*}
        \operatorname{ind} (\mathcal{B}U) \geq b(U)-d,
    \end{equation*}
    where $b(U)$ is the number of real linear factors of $U$, counted with multiplicities.
\end{theorem}
If $\mathcal{B}U$ is a nonzero constant, we assume its index is zero and the theorems are trivial. So, throughout we assume that this is not the case. 

This paper focuses on proving Theorem~\ref{MAIN THEOREM}. Theorem~\ref{2026-12-09-thm1} follows from Theorem~\ref{MAIN THEOREM} by an elementary argument, see Subsection~\ref{subsection-conclusion}.

The paper is organized as follows. In order to make the presentation self-contained, in Sections~\ref{section-Winding Numbers}, \ref{section-Stable Polynomials} and \ref{section-Differential Polynomial Ring and an Euclidean Algorithm} we discuss the tools that we need for the proof of Theorem~\ref{MAIN THEOREM}. More specifically, in Section~\ref{section-Winding Numbers}, we recall the basic properties of winding numbers. Lemma~\ref{2026-11-26-lem-cauchyindex} expresses the winding number of a real analytic curve in $\R^2$ in terms of the sign changes of its real part. The comparison lemma, Lemma~\ref{2026-11-26-lem-comparison},  plays a central role in the proof of Theorem~\ref{MAIN THEOREM}. In Section~\ref{section-Stable Polynomials}, we investigate certain properties of stable polynomials (these are polynomials, having all their zeros below the real axis). Lemma~\ref{2026-11-19-lem1} establishes the positivity of its associated Hankel determinants. In Section~\ref{section-Differential Polynomial Ring and an Euclidean Algorithm}, we introduce a ring of differential operators and develop an analogue of the Euclidean division algorithm. In Corollary~\ref{2026-11-11-cor1} we obtain a determinant criterion for the existence of a complete Euclidean chain with positive remainders. 

In Section~\ref{section-the operator B and its action on U}, we associate a stable polynomial with the operator $\mathcal{B}$ and express its action on homogeneous polynomials in both affine and polar coordinates. In Section~\ref{section-Two Euclidean Chains}, using the results of Sections~\ref{section-Stable Polynomials} and \ref{section-Differential Polynomial Ring and an Euclidean Algorithm}, we construct complete Euclidean chains with positive remainders in both coordinate systems (Theorem~\ref{cor:affinechain} and Theorem~\ref{2026-11-26-cor-thetachain}). Finally, in Section~\ref{section-Proof of the Main Theorem}, we apply the comparison lemma to the complete Euclidean chain in polar coordinates and complete the proof of Theorem~\ref{MAIN THEOREM} and Theorem~\ref{2026-12-09-thm1}.

%************************************************************************************************************************
\section{Winding Numbers}
\label{section-Winding Numbers}
%************************************************************************************************************************
In this section we recall the notion of a winding number of a curve in the plane and its basic properties. We express the winding number through the sign changes of the real and imaginary parts of the curve and we prove a comparison lemma, which is the main tool in Section~\ref{section-Proof of the Main Theorem}.

%(see \cite[Ch.~4]{Ahlfors1979}, \cite{Roe2015} or \cite{Fulton1995})

\subsection{Winding numbers of closed curves}
\label{subsection-Winding numbers of closed curves}

We give the definition of winding number and its basic properties we need in this subsection. For more details see \cite[Ch.~3]{Roe2015}. 

For a continuous closed curve $\gamma : [0, 2\pi] \to \C \setminus \{ 0 \}$, there is a continuous $\varphi : [0, 2\pi] \to \R$, such that
$$
\gamma(t) = \abs{\gamma(t)} e^{i\varphi(t)}.
$$
We call $\varphi$ a \textit{continuous argument} of $\gamma$. It is unique up to addition of a constant integer multiple of $2\pi$. Recall that the \textit{winding number} of $\gamma$ around 0 is
\begin{equation*}
    \operatorname{wind}(\gamma) = \frac{\varphi(2\pi) - \varphi(0)}{2\pi} = \frac{1}{2\pi i} \int_0^{2\pi } \frac{\gamma'(t)}{\gamma(t)} dt,
\end{equation*}
whenever the integral is defined.
Closedness gives $e^{i\varphi(2\pi)}=e^{i\varphi(0)}$, so the quotient is an integer and is independent of the choice of $\varphi$. It counts the number of times $\gamma$ winds counterclockwise around 0. We shall use the following rules. 

\begin{lemma}
    \label{2026-11-26-lem-windrules}
    Let $\gamma, \gamma_1, \gamma_2 : [0,2\pi]\to\C\setminus\{0\}$ be continuous closed curves.
    \begin{enumerate}[label=(\roman*), ref=\roman*]
        \item \label{2026-11-26-lem-windrules-item1} $\operatorname{wind}(\gamma_1\gamma_2)=\operatorname{wind}(\gamma_1)+\operatorname{wind}(\gamma_2)$ and $\operatorname{wind}(\overline\gamma)=-\operatorname{wind}(\gamma)$.
%       \item \label{2026-11-26-lem-windrules-item2} If $c$ is either a nonzero constant on $\C$ or a smooth function positive everywhere on $[0, 2\pi]$, then $\operatorname{wind}(c\gamma)=\operatorname{wind}(\gamma)$.
        \item \label{2026-11-26-lem-windrules-item3} If $\gamma$ does not meet the ray $\{\rho e^{i\alpha}:\rho\geq0\}$, then $\operatorname{wind}(\gamma)=0$.
        \item \label{2026-11-26-lem-windrules-item4} If $\abs{\gamma_1(t)-\gamma_2(t)}<\abs{\gamma_2(t)}$ for all $t$, then $\operatorname{wind}(\gamma_1)=\operatorname{wind}(\gamma_2)$.
        \item \label{lem-windrules-homotopy} If $\gamma_s(t)$ is continuous in $(s,t)\in[1,2]\times[0,2\pi]$, never zero, and $\gamma_s(0)=\gamma_s(2\pi)$ for every $s$, then $\operatorname{wind}(\gamma_1)=\operatorname{wind}(\gamma_2)$.
    \end{enumerate}
\end{lemma}

\begin{proof}
    Let $\varphi,\varphi_1,\varphi_2$ be continuous arguments of $\gamma,\gamma_1,\gamma_2$. Then $\varphi_1+\varphi_2$ and  $-\varphi$ are continuous arguments of $\gamma_1\gamma_2$ and $\overline\gamma$, which gives (\ref{2026-11-26-lem-windrules-item1}). 
    
    For (\ref{2026-11-26-lem-windrules-item3}), the argument function $\varphi$ cannot equal to $\alpha + 2 k \pi$ for any $k \in \Z$, so by continuity its image must lie in an open interval $(\alpha + 2k\pi,\alpha+(2k+2)\pi)$ for some $k \in\Z$. Then $\abs{\varphi(2\pi)-\varphi(0)}<2\pi$, and since this difference is an integer multiple of $2\pi$, it is $0$. 
    
    For (\ref{2026-11-26-lem-windrules-item4}), the image of the curve $\gamma_1/\gamma_2$ is in the disk $\{w:\abs{w-1}<1\}$, which does not meet the ray $(-\infty,0]$. So $\operatorname{wind}(\gamma_1/\gamma_2)=0$ by (\ref{2026-11-26-lem-windrules-item3}), and $\operatorname{wind}(\gamma_1)=\operatorname{wind}(\gamma_2)+\operatorname{wind}(\gamma_1/\gamma_2)=\operatorname{wind}(\gamma_2)$ by (\ref{2026-11-26-lem-windrules-item1}). 
    
    For (\ref{lem-windrules-homotopy}), the set $[1,2]\times[0,2\pi]$ is compact, so $\abs{\gamma_s(t)}\geq c$ there for some $c>0$. Since $(s,t)\mapsto\gamma_s(t)$ is uniformly continuous, we can choose $1=s_0<s_1<\cdots<s_N=2$, such that $\abs{\gamma_{s_{k+1}}(t)-\gamma_{s_k}(t)}<c$ for all $k$ and $t$. Then (\ref{2026-11-26-lem-windrules-item4}) gives $\operatorname{wind}(\gamma_{s_{k+1}})=\operatorname{wind}(\gamma_{s_k})$ for each $k$, in particular $\operatorname{wind}(\gamma_1)=\operatorname{wind}(\gamma_2)$.
\end{proof}

Part (\ref{2026-11-26-lem-windrules-item4}) of Lemma~\ref{2026-11-26-lem-windrules} is a form of Rouch\'e's theorem.
If $f$ is continuous in a neighbourhood of $\partial{\Disk}$, with no zeros on $\partial \Disk$, define its {\it winding number around $0$} as
$$
\operatorname{wind}(f) \Def \operatorname{wind}(f(e^{it})).
$$
If $f$ is meromorphic in a neighborhood of $\overline{\Disk}$, by the argument principle \cite[Ch.~4, \S5.2]{Ahlfors1979}, $\operatorname{wind}(f)$ is the number of zeros minus the number of poles of $f$ in $\Disk$, counted with multiplicities. 

If $f$ is continuous in a neighborhood of $0$ and has an isolated zero at $0$, then there is $r > 0$, such that $f$ does not vanish on the set $\{ z: 0 < \abs{z} < r\}$. By part (\ref{lem-windrules-homotopy}) of Lemma~\ref{2026-11-26-lem-windrules}, for all $0 < r_1, r_2 < r$, we have
\begin{equation*}
    \operatorname{wind}(f(r_1e^{it})) = \operatorname{wind}(f(r_2e^{it})).
\end{equation*}
This value is the index of $f$ at $0$.

In our setting, $\mathcal{B}U$ is a homogeneous polynomial of degree $n-d$. The assumption that $\mathcal{B}U$ has an isolated zero at $0$ is equivalent to the fact that $\mathcal{B}U$ never vanishes on $\R^2 \setminus \{ 0 \}$. Therefore,
\begin{equation}
    \label{2026-12-07-eq1}
    \operatorname{ind} (\mathcal{B}U) = \operatorname{wind} (\mathcal{B}U).
\end{equation}
In this paper, we estimate the index of $\mathcal{B}U$ by considering the winding number of the curve of $\mathcal{B}U$ restricted to the unit circle.

%\begin{remark}
 %   \label{2026-11-26-rem-index}
%    Let $F$ be a continuous complex valued function defined near $0\in\R^2$, with an isolated zero at $0$. The winding number of $t\mapsto F(re^{it})$ does not depend on $r$ for small $r>0$, because these curves are homotopic through closed curves which avoid $0$; this common value is the \textit{index} of $F$ at $0$ \cite{Milnor1965,Roe2015}. If $F$ is a homogeneous polynomial of degree $e$ in $x$ and $y$ without zeros on the unit circle, then $F(re^{it})=r^eF(e^{it})$, so by Lemma~\ref{2026-11-26-lem-windrules}(\ref{2026-11-26-lem-windrules-item2}) the index of $F$ at $0$ is $\operatorname{wind}(F)$.
%\end{remark}

\subsection{Winding numbers and sign changes}
In this and next subsection we assume that all functions are 
\begin{align}
\label{2026-12-02-assump}
\mbox{real-valued, not identically zero, real analytic on $\R$, and $2\pi$-periodic. }
\end{align}

Let $u(\theta)$ be such a function and $a\in\R$. The \textit{order} $\ord_au$ of $u$ at $a$ is the smallest $k\geq0$ with $u^{(k)}(a)\neq0$. In particular, $\ord_au=0$ if and only if $u(a)\neq0$. A real analytic function which is not identically zero has only isolated zeros, each of finite order (\cite[Chapter 1]{KrantzParks2002}); so $u$ has only finitely many zeros in $[0,2\pi)$. By Taylor's formula, with $k:=\ord_au$, we have
\begin{equation*}
    u(\theta)=\frac{u^{(k)}(a)}{k!}(\theta-a)^{k}(1+o(1)) \text{, as $\theta\to a$,}
\end{equation*}
hence, $\sgn u(a^+) = \sgn u^{(k)}(a)$ and $\sgn u(a^-) = \sgn ((-1)^{k} u^{(k)}(a))$.
Define the \textit{half-jump} of $u$ at $a$ as
\begin{equation}
    \label{2026-11-26-eq-halfjump}
    J_a(u)\Def\frac12\big(\sgn u(a^+)  -\sgn u(a^-)\big)= \begin{cases}
        0 & \text{$\ord_au$ even}, \\
        \sgn u(a^+) & \text{$\ord_au$ odd}.
    \end{cases}
\end{equation}
In particular, $J_a(u) = 0$ when $u(a) \neq 0$. In fact, $J_a(u)$ is the \textit{Cauchy index} of $1/u$ at $a$ (see \cite{Cauchy1831}, also \cite{Eisermann2012} and \cite[Section 10.6] {RahmanSchmeisser2002}).

\begin{lemma}
    \label{2026-11-26-lem-jumps}
    For $u$ satisfying \eqref{2026-12-02-assump}, we have $J_a(u)=0$ if $u(a)\neq0$ and
    \begin{align}
    \label{2026-11-26-lem-jumps-item1} 
    \sum_{a\in[0,2\pi)}J_a(u)=0.
    \end{align}
\end{lemma}

\begin{proof}
    The first claim in the lemma is clear from the definition and it shows that the sum is well-defined.  For  (\ref{2026-11-26-lem-jumps-item1}), choose $\theta_0$ with $u(\theta_0)\neq0$ and let $a_1<\cdots<a_N$ be the zeros of $u$ in $(\theta_0,\theta_0+2\pi)$. Put $a_0=\theta_0$ and $a_{N+1}=\theta_0+2\pi$. The sign of $u$ is constant on each interval $(a_j,a_{j+1})$, $0\leq j\leq N$, call it $\epsilon_j$. Then $J_{a_j}(u)=\frac12(\epsilon_j-\epsilon_{j-1})$ for $1\leq j\leq N$, and the sum of these numbers simplifies to $\frac12(\epsilon_N-\epsilon_0)=\frac12(\sgn u(\theta_0+2\pi)-\sgn u(\theta_0))=0$. By periodicity, the sum over $[0,2\pi)$ equals the sum over $[\theta_0,\theta_0+2\pi)$.
\end{proof}

For two functions $u$ and $v$, it follows from the power series expansion at $a$, that $\ord_a(uv)=\ord_au+\ord_av$. Therefore
\begin{equation}
\label{2026-11-26-eq-halfjumpprod}
    J_a(uv)= \begin{cases}
        0 & \text{$\ord_au + \ord_av$ even} ,\\
         \sgn u(a^+)   \sgn v(a^+)  & \text{$\ord_au + \ord_av$ odd}.
    \end{cases}
\end{equation}
In particular, if $u > 0$, then $J_a(uv) = J_a(v).$
Note that we have 
\begin{align}
\label{2026-12-02-ident}
J_a(-uv)= - J_a(uv).
\end{align}

The following lemma proves an analogue of the Cauchy index formula, see \cite[Theorem 11.1.3 and Remark 11.1.4]{RahmanSchmeisser2002}, in terms of half jumps.

\begin{lemma}
    \label{2026-11-26-lem-cauchyindex}
    Let $u$ and $v$ satisfy \eqref{2026-12-02-assump} and have no common zeros, then 
    \begin{equation}
        \label{2026-11-26-eq-cauchyindex}
        \operatorname{wind}(u+iv)=\frac12\sum_{\substack{a\in[0,2\pi)\\ v(a)=0}}\sgn u(a)\,J_a(v) = \frac12\sum_{\substack{a\in[0,2\pi)\\ v(a)=0}}J_a(uv).
    \end{equation}
\end{lemma}

\begin{proof}
Since $u$ and $v$ have no common zeros, the closed curve $\theta\mapsto u(\theta)+iv(\theta)$, $\theta\in[0,2\pi]$, does not pass through $0$ and $ \operatorname{wind}(u+iv)$ is well-defined. The two sums agree, since $u(a)\neq0$ at every zero $a$ of $v$, so that $J_a(uv)=\sgn u(a)J_a(v)$ by \eqref{2026-11-26-eq-halfjump} and \eqref{2026-11-26-eq-halfjumpprod}. 
    
    Choose $\theta_0$ with $v(\theta_0)\neq0$, let $a_1<\cdots<a_N$ be the zeros of $v$ in $(\theta_0,\theta_0+2\pi)$, and put $a_0=\theta_0$, $a_{N+1}=\theta_0+2\pi$. (The case $N=0$ is trivial.) On each interval $\theta \in (a_{j}, a_{j+1})$, the curve $u+iv$ lies in either the open upper or lower half-planes. Let $A(\theta)$ be the argument of $u+iv$ at $\theta$ in $(0,\pi)$ in the first case and in $(-\pi,0)$ in the second case. Then $A$ is continuous on each interval $(a_j,a_{j+1})$. Also choose $\varphi$ a continuous argument of $u+iv$ on $[\theta_0,\theta_0+2\pi]$. On each interval $(a_j,a_{j+1})$, the function $\varphi-A$ is constant with values in $2\pi\Z$.

     For each $1\leq j\leq N$, we have $u(a_j)\neq0$. If $u(a_j)>0$, then $A(\theta)\to0$ as $\theta\to a_j$ from either side, so $\varphi-A$ takes the same value on both sides of $a_j$. If $u(a_j)<0$, then $A(\theta)\to \pi\sgn v(a_j^+)$ as $\theta\to a_j^+$ or 
     $A(\theta)\to\pi \sgn v(a_j^-)$ as
     $\theta\to a_j^-$.
     So $A$ jumps by $2\pi J_{a_j}(v)$ at $a_j$, and $\varphi-A$ jumps by $-2\pi J_{a_j}(v)$. Since $A(\theta_0+2\pi)=A(\theta_0)$ by periodicity, we obtain
    \begin{align*}
        2\pi\operatorname{wind}(u+iv)&=\varphi(\theta_0+2\pi)-\varphi(\theta_0) = (\varphi(\theta_0+2\pi)-A(\theta_0+2\pi))-(\varphi(\theta_0) - A(\theta_0))\\
        &= (\varphi(a_{N}^+)-A(a_N^+))-(\varphi(a_1^-) - A(a_1^-)) \\
        &= (\varphi(a_{N}^+)-A(a_N^+)) \\
        &\hspace{0.5cm}+\bigg( \sum_{j=2}^N -(\varphi(a_{j}^-)-A(a_j^-)) + (\varphi(a_{j}^-)-A(a_j^-)) \bigg) -(\varphi(a_1^-) - A(a_1^-)) \\
        &= (\varphi(a_{N}^+)-A(a_N^+)) \\
         &\hspace{0.5cm}+\bigg( \sum_{j=2}^N -(\varphi(a_{j}^-)-A(a_j^-)) + (\varphi(a_{j-1}^+)-A(a_{j-1}^+)) \bigg) -(\varphi(a_1^-) - A(a_1^-)) \\
        &= \sum_{j=1}^N (\varphi(a_{j}^+)-A(a_j^+)) - (\varphi(a_{j}^-)-A(a_{j}^-))  \\
        &=-2\pi\sum_{j:\,u(a_j)<0}J_{a_j}(v) \\
        &= 2\pi\sum_{j:\,u(a_j)<0} \sgn u(a_j)\,J_{a_j}(v)
    \end{align*}
    By (\ref{2026-11-26-lem-jumps-item1}), $\sum_j J_{a_j}(v)=0$, so we also have 
    $$ 
    \operatorname{wind}(u+iv)=\sum_{j:\,u(a_j)>0}J_{a_j}(v) = \sum_{j:\,u(a_j)>0}\sgn u(a_j)\,  J_{a_j}(v).
    $$ Taking the average of the two expressions, and using periodicity, we get the first equality in \eqref{2026-11-26-eq-cauchyindex}.
\end{proof}

\subsection{A Comparison Lemma for Winding Numbers}
In this subsection we prove a comparison lemma for winding numbers, see Lemma~\ref{2026-11-26-lem-comparison}. It is one of the main tools used in the proof of Theorem~\ref{MAIN THEOREM} in Section~\ref{section-Proof of the Main Theorem}. We state the lemma with a generalized version of winding number for curves $u+iv$, where $u$ and $v$ may have common zeros. Our definition is a modification of the \textit{projective winding number} defined in \cite[\S 2]{Titus1973}. 

For $u$, $v$ that are not identically zero and $a\in\R$, let
    \begin{align*}
        e_a(u,v)\Def\begin{cases}
J_a(uv)-\operatorname{ord}_a u,
&\operatorname{ord}_a u<\operatorname{ord}_a v,\\
-\operatorname{ord}_a v,
&\operatorname{ord}_a u\geq\operatorname{ord}_a v.
\end{cases}
        %\I{\ord_au<\ord_av}\,J_a(uv)-\min(\ord_au,\ord_av),
    \end{align*}
    Then, the {\it generalized winding number} of the curve $u+iv$ is defined by
    \begin{align}
    \label{2026-12-07-W}
        \mathcal W(u,v)\Def\frac12\sum_{a\in[0,2\pi)}e_a(u,v).
    \end{align}

If $v(a)\neq0$, then $\ord_av=0$ and $e_a(u,v)=0$, so only the finitely many zeros of $v$ contribute to the sum. If $u$ and $v$ have no common zeros then, at every zero $a$ of $v$, we have $\ord_au=0<\ord_av$, so $e_a(u,v)=J_a(uv)$ there, and Lemma~\ref{2026-11-26-lem-cauchyindex} gives $\mathcal W(u,v)=\operatorname{wind}(u+iv)$.

\begin{lemma}
    \label{2026-11-26-lem-Wprops}
        For $u$ and $v$ satisfying \eqref{2026-12-02-assump}, the following properties hold.
    \begin{enumerate}[label=(\roman*), ref=\roman*]
        \item \label{2026-11-26-lem-Wprops-item1} If $c$ is a positive function, then $\mathcal W(cu,v)=\mathcal W(u,cv)=\mathcal W(u,v)$.
        \item \label{2026-11-26-lem-Wprops-item2} $\mathcal W(u,v)=\mathcal W(v,-u)$.
    \end{enumerate}
\end{lemma}

\begin{proof}
    (\ref{2026-11-26-lem-Wprops-item1}) Multiplication by $c$ changes neither the orders nor 
    $\sgn u(a^+), \sgn v(a^+)$, so it does not change the numbers $e_a$. 
    
    (\ref{2026-11-26-lem-Wprops-item2}) It suffices to show that
    \begin{equation}
        \label{2026-11-30-eq1}
        e_a(u,v)-e_a(v,-u) = J_a(uv).
    \end{equation}
    Then summing the two sides of the equation over $a\in[0,2\pi)$ and using (\ref{2026-11-26-lem-jumps-item1}) for $uv$, we get $2\mathcal W(u,v)-2\mathcal W(v,-u)=0$.  
    
    By definition, $\ord_a u = \ord_a (-u)$. When $\ord_a u < \ord_a v$,
    \begin{equation*}
        e_a(u,v) - e_a(v,-u) = (J_a(uv)-\ord_a u) - (- \ord_a(-u)) = J_a(uv).
    \end{equation*}
    
    When $\ord_a u > \ord_a v$,
    \begin{equation*}
        e_a(u,v) - e_a(v,-u) = -\ord_a(v) - (J_a(v(-u)) - \ord_a v ) = -J_a(v(-u))= J_a(uv),
    \end{equation*}
    where the last equality follows from \eqref{2026-12-02-ident}.
    
    Finally, when $\ord_a u = \ord_a v$,
    \begin{equation*}
        e_a(u,v) - e_a(v,-u) = -\ord_a v - (- \ord_a u) = 0 = J_a(uv).
    \end{equation*}
    This establishes \eqref{2026-11-30-eq1} and hence (\ref{2026-11-26-lem-Wprops-item2}).
\end{proof}

The following lemma compares $\mathcal W$ for two consecutive pairs of a chain of functions $u,v,w$. 
In Section~\ref{section-Proof of the Main Theorem}, this chain will be
the operators of a Euclidean chain acting on functions.

\begin{lemma}[Comparison Lemma]
    \label{2026-11-26-lem-comparison}
    Suppose $v,w$ satisfy \eqref{2026-12-02-assump} and suppose that
    \begin{equation*}
        u \Def v'+\alpha v-rw \not \equiv 0,
    \end{equation*}
    where $\alpha$ and $r$ are real analytic $2\pi$-periodic functions with $r>0$. Then
    \begin{equation*}
        \mathcal W(u,v)-\mathcal W(v,w)\geq \big| \{a\in[0,2\pi):\ v(a)=0\ \text{and}\ \ord_aw\geq\ord_av\} \big|.
    \end{equation*}
\end{lemma}

\begin{proof}
    By Lemma~\ref{2026-11-26-lem-Wprops}(\ref{2026-11-26-lem-Wprops-item2}), $\mathcal W(v,w)=\mathcal W(w,-v)$. It is enough to show that
    \begin{equation}
        \label{2026-11-26-eq-localcomparison}
         e_a(u,v)-e_a(w,-v) 
         \left\{
         \begin{array}{ll}
         =2 & \mbox{if $v(a)=0$ and $\ord_aw\geq\ord_av$}, \\
         \ge 0 & \mbox{otherwise.}
         \end{array}
         \right.
    \end{equation}
    Indeed, by the definition of $\mathcal{W}$, summing \eqref{2026-11-26-eq-localcomparison} over $a\in[0,2\pi)$ and dividing by $2$, gives the lemma. It is easy to see that when $v(a) \neq 0$, we have $e_a(u,v) = e_a(w,-v) =0$. So for the rest of the proof assume $v(a)=0$. 
    
    Let $l=\ord_av\geq1$ and $m=\ord_aw\geq0$ and write
    \begin{equation*}
        v(\theta)=A(\theta-a)^l+O((\theta-a)^{l+1}),\qquad w(\theta)=B(\theta-a)^m+O((\theta-a)^{m+1}),
    \end{equation*}
    with real numbers $A,B\neq0$. We have $r(a)>0$ and
    \begin{align*}
        v'(\theta) &=lA(\theta-a)^{l-1}+O((\theta-a)^l), \\ 
        \alpha (\theta)v(\theta) &=O((\theta-a)^l), \\
        r(\theta)w(\theta) &=r(a)B(\theta-a)^m+O((\theta-a)^{m+1}).
    \end{align*}
    We consider three cases depending of the relationship between $m$ and $l$.

    \textit{Case 1.} If $m<l-1$, then $\ord_aw<\ord_av$, that is the condition in the first part of \eqref{2026-11-26-eq-localcomparison} is not satisfied. We have 
    $$
    u(\theta)=-r(a)B(\theta-a)^m+O((\theta-a)^{m+1}),
    $$ 
    so $\ord_au=m<l = \ord_a v$. We want to show that $J_a(uv)= -J_a(vw)$. Indeed, when $m+l$ is odd, we have 
    $$
    J_a(uv)= \sgn u(a^+)   \sgn v(a^+) = -\sgn(AB)=-J_a(vw)
    $$ 
    and when $m+l$ is even, we have $J_a(uv) = 0 =-J_a(vw)$. Hence 
    $$
    e_a(u,v)=J_a(uv)-m=-J_a(vw)-m=e_a(w,-v),
    $$
    where the last equality follows by \eqref{2026-12-02-ident}.
    
    \textit{Case 2.} If $m> l-1$, then $\ord_aw \ge \ord_av$ and the condition in the first part of \eqref{2026-11-26-eq-localcomparison} is  satisfied. We have 
    $$
    u(\theta)=lA(\theta-a)^{l-1}+O((\theta-a)^l),
    $$ 
    so $\ord_au=l-1<l=\ord_a v$. Next, $u(\theta)v(\theta)=lA^2(\theta-a)^{2l-1}+O((\theta-a)^{2l})$, thus $J_a(uv)=1$, by \eqref{2026-11-26-eq-halfjump}. Hence $e_a(u,v)=1-(l-1)=2-l$, while $e_a(w,-v)=-l$, and the difference is $2$.

    \textit{Case 3.} If $m=l-1$, then $\ord_aw<\ord_av$, that is the condition in the first part of \eqref{2026-11-26-eq-localcomparison} is not satisfied.  In this case 
    $$
    u(\theta)=(lA-r(a)B)(\theta-a)^{l-1}+O((\theta-a)^l)
    $$ 
    and we consider two sub-cases depending on whether  $lA$ and $r(a)B$ are equal or not.
    
    \textit{Case 3a.} If $m=l-1$ and $lA\neq r(a)B$, then $\ord_au=l-1<l = \ord_a v$, and both products $uv$ and $vw$ have odd order $2l-1$ at $a$. Hence
    \begin{align*}
        e_a(u,v)-e_a(w,-v) &= J_a(uv) - \ord_a u - (J_a(-wv) - \ord_a w) = J_a(uv) - J_a(-wv) \\
         &=\sgn\big(A(lA-r(a)B)\big)+\sgn(AB).
    \end{align*}
    If $AB<0$, then $A(lA-r(a)B)=lA^2-r(a)AB>0$ and the right hand side is $0$. If $AB>0$, then $\sgn(AB)=1$ and the right hand side is always nonnegative. 

    \textit{Case 3b.} If $m=l-1$ and $lA=r(a)B$, then $AB=lA^2/r(a)>0$ and $\ord_au\geq l = \ord_av$, so 
    $$
    e_a(u,v) - e_a(w,-v) =-l - ( J_a(-wv) - \ord_a w) = -l -(-\sgn(AB)-(l-1))=0.
    $$

    This proves \eqref{2026-11-26-eq-localcomparison} and hence the lemma. 
\end{proof}

%\begin{remark}
%    \label{2026-11-26-rem-Sturm}
%    If $u$ and $v$ have no common zeros and $v$ and $w$ have no common zeros, Lemma~\ref{2026-11-26-lem-comparison} says that $\operatorname{wind}(u+iv)\geq\operatorname{wind}(v+iw)$. This is the induction step in Loewner's theorem on winding numbers mentioned in Remark~\ref{2026-11-26-rem-purepower}, where $u$, $v$, $w$ are obtained from one function by constant coefficient operators \cite{Loewner1948,AlbersTabachnikov2022}. For polynomials instead of functions of $\theta$, inequalities of this kind between consecutive terms of a remainder sequence are the basis of Sturm's theorem \cite{BasuPollackRoy2006}. The point of Lemma~\ref{2026-11-26-lem-comparison} is that it allows variable coefficients $\alpha$ and $r$, common zeros, and that it records the gain at the zeros of $v$.
%\end{remark}

%************************************************************************************************************************
\section{Stable Polynomials}
\label{section-Stable Polynomials}
%************************************************************************************************************************

In this paper, a degree $d$ polynomial $s$ over $\C$ is called \textit{stable} if all its zeros lie strictly below the real axis. We note that our definition differs from other conventions. Often a polynomial is called stable if all its zeros lie in the closed lower half plane (\cite{Wagner2011}). In control theory, a polynomial is stable if all its zeros lie in the open left half-plane (also called Hurwitz stable, see \cite[Chapter XV, \S 6]{Gantmacher1959}). With our definition, stable polynomials correspond to the operators $\mathcal B$ (see Section~\ref{section-the operator B and its action on U}). In this section we present the properties of stable polynomials that are needed for Theorem~\ref{MAIN THEOREM}. 

Let the zeros of $s$ be $a_j - ib_j$, where $j = 1, \ldots, d$, $a_j, b_j \in \R$ and $b_j > 0$. We have 
\begin{equation}
    \label{2026-11-02-eq1}
    \operatorname{Im} \frac{s'(t)}{s(t)} = - \sum_{j=1}^d \frac{b_j}{(t-a_j)^2 + b_j^2} < 0, \,\,\, \mbox{ for $t \in \R$}.
\end{equation}
In particular, $ \operatorname{Im} s'/s$ has no real zeros nor real poles.

Write 
$$
s =: s_1 + i s_2, 
$$
where $s_1$ and $s_2$ are polynomials with real coefficients. 
Multiplying $s$ by a nonzero constant, we can assume that $s_2$ has degree $d$. In this case we have the following lemma.
\begin{lemma}
    \label{2026-11-16-lem1}
    Let $s = s_1 + i s_2$ be a stable polynomial of degree $d$, where $s_1$ and $s_2$ are polynomials with real coefficients. Assume $s_2$ has degree $d$. Then the following statements hold.
    \begin{enumerate}[label=(\roman*), ref=\roman*]
        \item \label{2026-11-16-lem1-item1} The zeros of $s_2$ are real and simple. Denote them by $\rho_1, \ldots, \rho_d$.
        \item \label{2026-11-16-lem1-item2} There are constants $\delta \in \R$ and $\omega_1, \ldots, \omega_d > 0$, such that
    \begin{equation}
        \label{2026-11-17-eq2}
        \frac{s_1(t)}{s_2(t)} = \delta + \sum_{j=1}^d \frac{\omega_j}{\rho_j - t}.
        \end{equation}
    \end{enumerate} 
\end{lemma}

\begin{proof}
    Let $s(t) = c \prod_{j=1}^d (t - (a_j - ib_j))$, where $c \in \C$ is the leading coefficient of $s$, and $a_j, b_j \in \R$ with $b_j > 0$. Write $c = \abs{c} e^{i\gamma}$ for some $\gamma \in \R$. By assumption, $\operatorname{Im} c = \abs{c} \sin \gamma \neq 0$, so $\gamma$ is not an integer multiple of $\pi$. 
    
    Define
    \begin{equation*}
        \theta(t) \Def \gamma + \sum_{j=1}^d  \operatorname{arccot} \Big( \frac{t-a_j}{b_j} \Big) 
    \end{equation*}
    for $t \in \R$. Since the argument of $t - (a_j - ib_j)$ is $\operatorname{arccot} ((t-a_j)/b_j)$, it follows that $s(t) = \abs{s(t)} e^{i\theta(t)}$, and in particular $s_2(t) = \abs{s(t)} \sin \theta(t)$. Note that 
    $$
    \lim_{t \to \infty} \theta(t) = \gamma \,\,\, \mbox{ and }\,\,\, \lim_{t \to -\infty} \theta(t) = \gamma + d \pi.
    $$ 
    Differentiating $\theta(t)$, 
    and using \eqref{2026-11-02-eq1}, we have 
$$
\theta'(t) =  - \sum_{j=1}^d \frac{b_j}{(t-a_j)^2 + b_j^2} < 0 \mbox{ for all $t$}. 
$$    
Hence $\theta(t)$ is strictly decreasing on $\R$, from $\gamma + d \pi$ to $\gamma$.
    Since $\gamma$ is not an integer multiple of $\pi$, there is an integer multiple of $\pi$ in $(\gamma + (j-1)\pi, \gamma+ j\pi)$ for all $j = 1, \ldots, d$. Call them $\theta_1, \ldots, \theta_d$. Because they are in the range of $\theta (t)$ and $\theta (t)$ is injective, there are distinct $\rho_1, \ldots, \rho_d \in \R$, such that $\theta(\rho_j) = \theta_j$ for all $j$. Then $s_2(\rho_j) = \abs{s(\rho_j)}\sin \theta_j = 0$ for all $j$. Since $s_2$ has degree $d$, $\rho_1, \ldots, \rho_d$ are all the zeros of $s_2$ and they are real and simple. This proves (\ref{2026-11-16-lem1-item1}).

    For (\ref{2026-11-16-lem1-item2}), first we note that $s_1(\rho_j) = s(\rho_j) \neq 0$ for all $j$, since $s$ has no real zeros. Also, by \eqref{2026-11-02-eq1}, we have
    \begin{equation*}
        0 < - \operatorname{Im} \frac{s'(\rho_j)}{s(\rho_j)} = - \operatorname{Im} \frac{s_1'(\rho_j) + i s'_2(\rho_j)}{s_1(\rho_j)} = - \frac{s_2'(\rho_j)}{s_1(\rho_j)}, \,\,\, \mbox{  for all $j$}.
    \end{equation*}    
    We claim that 
    \begin{equation}
        \label{2026-11-17-eq1}
        s_1(t) - \frac{\Re \; c}{\operatorname{Im} c} s_2(t) = \sum_{j=1}^d \frac{s_1(\rho_j)}{s'_2(\rho_j)} \frac{s_2(t)}{t - \rho_j}.
    \end{equation}
    When $t = \rho_j$, both sides of \eqref{2026-11-17-eq1} equal to $s_1(\rho_j)$. Since both sides are polynomials of degree at most $d-1$ and they agree on $d$ points, it follows that the identity holds. Setting 
    $\delta \Def \operatorname{Re} c/ \operatorname{Im} c$ and $\omega_j \Def -s_1(\rho_j)/s'_2(\rho_j)$ and dividing both sides of \eqref{2026-11-17-eq1} by $s_2(t)$, we get \eqref{2026-11-17-eq2}.
    This proves (\ref{2026-11-16-lem1-item2}).
\end{proof}

\begin{remark}
    \label{2026-11-26-rem1}
    Part (\ref{2026-11-16-lem1-item1}) of the above lemma is a special case of Hermite-Biehler Theorem, which states that all zeros of $s$ lie in the same open half-plane, either upper or lower, if and only if the zeros of $s_1$ and $s_2$ are real and strictly interlacing, see \cite[Section 6.3]{RahmanSchmeisser2002}. For part (\ref{2026-11-16-lem1-item2}), a more general result can be found in \cite[Theorem~3.4]{HoltzTyaglov2012}. 
\end{remark}

%Part (\ref{2026-11-16-lem1-item1}) of Lemma~\ref{2026-11-16-lem1} shows that if $s_2$ has degree $d$, then $s_1 \not \equiv 0$, otherwise $s(t) = is_2(t)$ has only real zeros and cannot be stable.  
Let 
$$
h(t) \Def s_1(t)/s_2(t). 
$$
By \eqref{2026-11-17-eq2}, we have $h(t)  \not \equiv 0$ and 
differentiating gives that $h'(t) > 0$, whenever $h(t)$ is finite. Moreover, equation \eqref{2026-11-17-eq2} shows that if $\operatorname{Im} t > 0$, then $\operatorname{Im} h(t) = \sum_{j=1}^d \omega_j \operatorname{Im}(t)/\abs{\rho_j - t}^2 > 0$. Thus $h$ maps the upper half-plane into its closure. Such functions are called \textit{Pick functions} \cite[Definition~4]{KozlovskiSands2009}. In particular $h$ is a real rational Pick function of degree $d$.

For an integer $1 \leq j \leq d$, consider the $j \times j$ real symmetric matrix $H_j(t)$, given by
\begin{equation}
    \label{2026-11-17-eq4}
    (H_j(t))_{k,l} \Def \frac{h^{(k+l-1)}(t)}{(k+l-1)!}, \,\, \mbox{ for $k,l = 1,\ldots, j$}.
\end{equation}
It is well-defined for all $t \in \R$, such that $h(t)$ is finite. The values $h^{(m)}(t)/m!$ are the Taylor coefficients of $h$ at $t$, so $H_j(t)$ is the \textit{Hankel matrix} of the Taylor coefficients of $h(t)$. Let
$$
\tau_j(t) \Def \det H_j(t).
$$ 
The determinants $\tau_j(t)$ govern Pad\'e approximation of $h(t)$, see \cite{BakerGravesMorris1996,Gragg1972} and \cite[Lemma~2 and Corollary~2]{KozlovskiSands2009}. 

\begin{lemma}
    \label{2026-11-19-lem1}
    Assume $s_2$ has degree $d$ and $h(t)$ is finite at $t \in \R$. Then
    \begin{equation}
        \label{2026-11-26-eq2}
        \tau_j(t)=
        \sum_{\substack{I \subseteq \{ 1, \ldots, d \}\\|I|=j}}\frac{c_I}{\prod_{k \in I}(\rho_k-t)^{2j}},
    \end{equation}
    where $c_I > 0 $ are constants. In particular, $\tau_j(t) > 0$. 
\end{lemma}

\begin{proof}
    Consider the $j \times d$ matrix $N(t)$, defined by $(N(t))_{k,l} \Def \sqrt{\omega_l}/(\rho_l - t)^k$. Explicitly,
    \begin{equation*}
N(t)=
\begin{pmatrix}
\dfrac{\sqrt{\omega_1}}{\rho_1-t}
&
\dfrac{\sqrt{\omega_2}}{\rho_2-t}
&
\cdots
&
\dfrac{\sqrt{\omega_d}}{\rho_d-t}
\\
\dfrac{\sqrt{\omega_1}}{(\rho_1-t)^2}
&
\dfrac{\sqrt{\omega_2}}{(\rho_2-t)^2}
&
\cdots
&
\dfrac{\sqrt{\omega_d}}{(\rho_d-t)^2}
\\
\vdots&\vdots&&\vdots
\\
\dfrac{\sqrt{\omega_1}}{(\rho_1-t)^j}
&
\dfrac{\sqrt{\omega_2}}{(\rho_2-t)^j}
&
\cdots
&
\dfrac{\sqrt{\omega_d}}{(\rho_d-t)^j}
\end{pmatrix}.
    \end{equation*}
Then we have
\begin{align*}
(N(t)N(t)^{T})_{k,l} &=\sum_{\alpha=1}^{d}(N(t))_{k,\alpha}(N(t))^T_{\alpha, l} =\sum_{\alpha=1}^{d}(N(t))_{k,\alpha}(N(t))_{l,\alpha} =\sum_{\alpha=1}^{d}
\frac{\omega_\alpha}{(\rho_\alpha-t)^{k+l}}.
\end{align*}
Using \eqref{2026-11-17-eq2}, we have
\begin{equation*}
    (H_j(t))_{k,l} =\frac{h^{(k+l-1)}(t)}{(k+l-1)!} = \frac{1}{(k+l-1)!} \bigg( \delta + \sum_{\alpha=1}^d \frac{\omega_\alpha}{\rho_\alpha - t} \bigg)^{(k+l-1)} = \sum_{\alpha=1}^d \frac{\omega_\alpha}{(\rho_\alpha - t)^{k+l}}.
\end{equation*}
Therefore $H_j(t) = N(t)N(t)^T$. Applying Cauchy-Binet formula gives 
\begin{align}
\label{2026-11-26-eq1}
\tau_j(t) = \det(N(t)N(t)^T)
=
\sum_{\substack{I\subseteq\{1,\ldots,d\}\\ |I|=j}}
\det(N_I(t))^2,
\end{align}
where $N_I(t)$ consists of the columns of $N(t)$ indexed by $I$. 
Let $I = \{ k_1, \ldots, k_j \}$, where $1 \le k_1 < \cdots < k_j \le d$. Factoring out $\sqrt{\omega_{k_\alpha}}/(\rho_{k_\alpha} - t)$ from column $\alpha$ of $N_I$, for $\alpha = 1, \ldots, j$, we get
\begin{equation*}
\det N_I(t)
=
\bigg(\prod_{k\in I}
\frac{\sqrt{\omega_k}}{\rho_k-t}\bigg)
\det
\begin{pmatrix}
1&1&\cdots&1\\
(\rho_{k_1}-t)^{-1}
&
(\rho_{k_2}-t)^{-1}
&
\cdots
&
(\rho_{k_j}-t)^{-1}
\\
\vdots&\vdots&&\vdots\\
(\rho_{k_1}-t)^{-(j-1)}
&
(\rho_{k_2}-t)^{-(j-1)}
&
\cdots
&
(\rho_{k_j}-t)^{-(j-1)}
\end{pmatrix}.
\end{equation*}
The matrix on the right hand side is a Vandermonde matrix. Therefore
\begin{align*}
\det N_I(t)
&=
\bigg(\prod_{k\in I}
\frac{\sqrt{\omega_k}}{\rho_k-t}\bigg)
\prod_{\substack{k<l\\ k,l\in I}}
\bigg(
\frac1{\rho_l-t}-\frac1{\rho_k-t}
\bigg)
=\bigg(\prod_{k\in I}
\frac{\sqrt{\omega_k}}{\rho_k-t}\bigg)
\prod_{\substack{k<l\\ k,l\in I}}
\bigg(
\frac{\rho_k - \rho_l}{(\rho_k-t)(\rho_l-t)}
\bigg) \\
&=
\frac{
1
}{
\prod_{k\in I}(\rho_k-t)^j
}
\bigg(\prod_{k\in I}\sqrt{\omega_k}\bigg)
\prod_{\substack{k<l\\ k,l\in I}}
(\rho_k-\rho_l).
\end{align*}
Setting
\begin{equation*}
    c_I \Def \bigg(\prod_{k\in I}\omega_k\bigg)
\prod_{\substack{k<l\\ k,l\in I}}
(\rho_k-\rho_l)^2 > 0,
\end{equation*}
we have
\begin{equation*}
    \det(N_I(t))^2 = \frac{c_I}{\prod_{k\in I}(\rho_k-t)^{2j}}.
\end{equation*}
Substitute this back into \eqref{2026-11-26-eq1} gives \eqref{2026-11-26-eq2}.
\end{proof}

%\begin{lemma}
%    \label{2026-11-19-lem1}
%    Assume $s_2$ has degree $d$ and $h(t)$ is finite for $t \in \R$, then $H_j(t)$ is positive definite. 
%\end{lemma}

%\begin{proof}
%Using \eqref{2026-11-17-eq2}, we have
%    \begin{equation*}
%        (H_j(t))_{k,l} = \frac{1}{(k+l-1)!} \bigg( d + \sum_{\alpha=1}^d \frac{\omega_\alpha}{\rho_\alpha - t} \bigg)^{(k+l-1)} = \sum_{\alpha=1}^d \frac{\omega_\alpha}{(\rho_\alpha - t)^{k+l}}.
%    \end{equation*}
%    Hence taking any $x \in \R^j \setminus \{ 0 \}$, we get
%    \begin{align*}
%        x^T H_j(t) x &= \sum_{k,l =1}^j x_k x_l \sum_{\alpha=1}^d \frac{\omega_\alpha}{(\rho_\alpha - t)^{k+l}} 
%         = \sum_{\alpha=1}^d \omega_\alpha \sum_{k,l =1}^j \frac{x_k x_l}{(\rho_\alpha - t)^{k+l}}
%         =  \sum_{\alpha=1}^d \omega_\alpha \bigg( \sum_{k=1}^j \frac{x_k}{(\rho_\alpha - t)^{k}} \bigg)^2 > 0.
%    \end{align*}
%    The last expression is strictly positive because $\omega_\alpha > 0$ for all $\alpha$ and $x \neq 0$. 
%\end{proof}

%************************************************************************************************************************
\section{A Differential Polynomial Ring and the Euclidean Division Algorithm}
\label{section-Differential Polynomial Ring and an Euclidean Algorithm}
%************************************************************************************************************************
\subsection{Definitions}
Let $g(t)$ be an analytic function over $\R$ and $D \Def d/dt$. Then for $j \geq 0$, $D^j$ acts on $g(t)$ by $D^jg(t) = g^{(j)}(t)$. Consider now linear combinations of the operators $D^j$, where the coefficients are analytic functions. For example, if $p_1(t)$ and $p_2(t)$ are analytic functions over $\R$, then we have $(p_1(t) D^j + p_2(t) D^k)g(t) = p_1(t)g^{(j)}(t) + p_2(t) g^{(k)}(t)$. More generally, consider the commutative ring $\mathcal{F}$ of complex-valued, real analytic functions on $\R$ and the ring of operators
\begin{equation*}
    \mathcal{F}[D] \Def \bigg\{ \sum_{j=0}^m p_j(t)D^j : p_j(t) \in \mathcal{F} \text{ and } m \geq 0  \bigg\}.
\end{equation*}
We want the addition $+$ and the multiplication $\cdot$ in $\mathcal{F}[D]$, defined in a way, such that for any $P_1, P_2 \in \mathcal{F}[D]$, we have
\begin{align*}
    &(P_1 + P_2) g = P_1 g + P_2 g \,\, \text{ and } \,\, (P_1 \cdot P_2) g = P_1(P_2g), \mbox{ for all $g \in \mathcal{F}$.
}
\end{align*}
The usual addition on polynomial rings already satisfy the first equation. For multiplication, notice that
\begin{equation*}
    (p_j(t)D^j)  ((q_k(t)D^k) g(t)) = 
p_j(t) \sum_{l=0}^{j}
\binom{j}{l}
q_k^{(l)}(t)D^{j+k-l} g(t). 
\end{equation*}
Therefore we define
\begin{equation}
    \label{2026-11-12-eq1}
    (p_j(t)D^j) \cdot  (q_k(t)D^k) \Def 
p_j(t) \sum_{l=0}^{j}
\binom{j}{l}
q_k^{(l)}(t)D^{\,j+k-l}
\end{equation}
and extend the multiplication $\cdot$ to $\mathcal{F}[D]$ using the distributive law. 
That is, operator products $D^j\cdot P(t)$ mean composition with $D^j$, rather than differentiation of the coefficients alone.
The multiplication is associative since composition of maps is associative. It is not commutative in general. For example, if $p \in \mathcal{F} \subset \mathcal{F}[D]$, we have 
\begin{align}
\label{2026-12-03-ident}
D\cdot p = pD + p' \,\, \mbox{ and } \,\, p \cdot D = p D.
\end{align}
More generally, we have the following lemma.

\begin{lemma}
\label{2026-12-03-lem}
Let $q(t)\in\mathcal F$ and let $P(t)\in\mathcal F[D]$, then we have
$$
D^j\cdot\bigl(q(t)P(t)\bigr) 
 =\sum_{\ell=0}^{j}\binom{j}{\ell}
 q^{(\ell)}(t)\bigl(D^{j-\ell}\cdot P(t)\bigr).
$$
\end{lemma}

\begin{proof}
Applying \eqref{2026-11-12-eq1} with $p_j=1$ and $k=0$ gives
\[
 D^j\cdot q(t)
 =\sum_{\ell=0}^{j}\binom{j}{\ell}q^{(\ell)}(t)D^{j-\ell}.
\]
By associativity, multiplying on the right by $P(t)$ yields
\[
 D^j\cdot\bigl(q(t)P(t)\bigr) = D^j\cdot\bigl(q(t) \cdot P(t)\bigr)
= \bigl(D^j\cdot q(t) \bigr) \cdot P(t)
 =\sum_{\ell=0}^{j}\binom{j}{\ell}
 q^{(\ell)}(t)\bigl(D^{j-\ell}\cdot P(t)\bigr),
\]
where the first equality follows easily from the second identity in \eqref{2026-12-03-ident}.
\end{proof}

The ring $\mathcal F[D]$ was studies by Ore \cite{Ore1933}, as an example of the non-commutative polynomial ring, in which division with remainder by a monic element is possible as for ordinary polynomials (see next subsection). See also \cite[Ch.~2]{vanderPutSinger2003} and \cite{BronsteinPetkovsek1996} for algebraic development on differential rings.

We note that an operator $P(t)=\sum_{j=0}^dp_j(t)D^j$ is completely determined by its action on polynomial functions of degree less than or equal to $d$. Indeed, for $t_0\in\R$ and $0 \leq k \leq d$, applying $P(t)$ to $(t-t_0)^k/k!$ and evaluating at $t_0$ gives $p_k(t_0)$.

An operator $P(t)=\sum_{j=0}^d p_j(t)D^j\in\mathcal F[D]$ is {\it monic} if $p_d(t) \equiv 1$ and its {\it degree} is the highest power of $D$ with coefficient that is not identically zero. For  an integer $l$, we write $\operatorname{coeff}_lP$ for the coefficient $p_l(t)$ of $D^l$ in $P(t)$ (it is zero if $l<0$ or $l> \deg P$). If the operator $P(t)$ has complex-valued coefficients, we write $$\operatorname{Re}P(t)\Def\sum_j(\operatorname{Re}p_j(t))D^j, \;\; \text{and} \;\;\;\operatorname{Im}P(t)\Def\sum_j(\operatorname{Im}p_j(t))D^j,$$
so that $P(t)=\operatorname{Re}P(t)+i\operatorname{Im}P(t)$.

\subsection{An Application of the Euclidean Algorithm}
\label{subsection-euclid}
Let $\mathcal{R} \subseteq \mathcal{F}$ be a subring which is closed under differentiation and contains $1/p$ for every $p\in\mathcal R$ which has no zeros on $\R$. (In the last paragraph of this subsection, we describe the two subrings that we need.) Thus the units of $\mathcal R$ are its elements without zeros on $\R$, and $\mathcal R[D]$ is closed under the product $\cdot$. Let $R_0, R_1 \in \mathcal{R}[D]$ be two monic operators of degrees $d$ and $d-1$ respectively, that is,
\begin{align*}
    R_0(t) &\Def D^d + p_{d-1}(t) D^{d-1} + \cdots + p_1(t) D + p_0(t) \text{, and }  \\
    R_1(t) &\Def D^{d-1} + q_{d-2}(t) D^{d-2} + \cdots + q_1(t) D + q_0(t).
\end{align*}
In this subsection, we use the Euclidean algorithm to produce a chain of operators $R_0, R_1, R_2, \ldots$, where the degree of $R_j$ is $d-j$. If $d=1$, define $R_0 =: D + \alpha_1$ and $R_1 =1$ and stop. For $d \ge 2$, since $R_0$ and $R_1$ are monic, we can apply the Euclidean algorithm to divide $R_0$ by $R_1$ and get a unique monic quotient of degree one and a unique remainder of degree at most $d-2$. That is, there is a unique $\alpha_1 \in \mathcal{R}$ and a unique $X_1 \in \mathcal{R}[D]$ of degree at most $d-2$, such that
\begin{equation*}
    R_0(t) = (D + \alpha_1(t)) \cdot R_1(t) - X_1(t).
\end{equation*}
Indeed, by \eqref{2026-11-12-eq1}, 
$$
D\cdot R_1(t)=D^d+q_{d-2}(t)D^{d-1}+(\text{terms of degree at most }d-2), 
$$
so comparing the coefficients of $D^{d-1}$ on both sides shows that
\begin{equation*}
%    \label{2026-11-26-eq6}
    \alpha_1(t) := p_{d-1}(t)- q_{d-2}(t).
\end{equation*}
With this $\alpha_1(t)$, the operator $X_1(t)\Def(D+\alpha_1(t))\cdot R_1(t)-R_0(t)\in\mathcal R[D]$ has degree at most $d-2$. Let 
$$
r_1(t)\Def\operatorname{coeff}_{d-2}X_1(t).
$$ 
If $r_1(t)$ vanishes nowhere on $\R$, then we define 
$$
R_2(t)\Def r_1^{-1}(t)X_1(t) \in \mathcal{R}[D],
$$ 
which is monic of degree $d-2$ and write
\begin{equation*}
    R_0(t) = (D + \alpha_1(t)) \cdot R_1(t) - r_1(t)R_2(t).
\end{equation*}
Since $R_1$ and $R_2$ are monic operators of degree $d-1$ and $d-2$ respectively, we can apply the same argument to them. Repeating this process, we get monic $R_0(t), R_1(t), \ldots, R_k(t) \in  \mathcal{R}[D]$ of degree $d, d-1,\ldots, d-k$ respectively, with corresponding $\alpha_1(t), \ldots, \alpha_{k-1}(t) \in \mathcal{R}$ and $r_1(t), \ldots, r_{k-1}(t)$, non-vanishing on $\R$, such that for $1 \leq j \leq k-1$,
\begin{equation}
    \label{2026-12-05-eq1}
    R_{j-1}(t) = (D + \alpha_j(t)) \cdot R_j(t) - r_j(t) R_{j+1}(t).
\end{equation}
If $k\leq d-1$, the next step divides $R_{k-1}(t)$ by $R_k(t)$: there are a unique $\alpha_k(t)\in\mathcal R$ and a unique $X_k(t)\in\mathcal R[D]$ of degree at most $d-k-1$ with 
$$
R_{k-1}(t)=(D+\alpha_k(t))\cdot R_k(t)-X_k(t)
$$ 
and we put
\begin{equation*}
    r_k(t)\Def\operatorname{coeff}_{d-k-1}X_k(t) .
\end{equation*}
If $r_k(t)$ vanishes nowhere on $\R$, we put $R_{k+1}(t)\Def r_k^{-1}(t)X_k(t)$ and continue. Otherwise the process stops at $k$. In particular it stops if $\deg X_k(t)<d-k-1$ (then $r_k(t)\equiv0$) or if $\deg X_k(t)=d-k-1$ and its leading coefficient $r_k(t)$ has a zero on $\R$. If the above intermediary conditions are not met, the process ends with $R_d(t)$, which is monic of degree $0$, that is, $R_d(t)=1$. Since $R_{d-1}(t)$ is a monic operator of degree $1$, we define $\alpha_d(t)$ by
\begin{equation*}
    R_{d-1}(t) =: D + \alpha_d(t).
\end{equation*}

It follows that $R_j, \alpha_j$ and $r_j$ we obtained in this process are unique.
We call $R_0, R_1, \ldots, R_k$ obtained in this process a \textit{Euclidean chain} of \textit{length} $k$ produced by $R_0$ and $R_1$. If $k = d$, we say that $R_0$ and $R_1$ produce a \textit{complete Euclidean chain}. We also call $r_j$ the \textit{$j$-th remainder} of the chain produced by $R_0$ and $R_1$. We set $r_j \equiv 0$ for all $r_j$ that are not defined in the process. Our construction of a Euclidean chain  is simmilar to the classical Sturm
sequence, which starts with a polynomial $f$ in $\R[x]$ and its derivative $f'$, as $R_0$ and $R_1$ respectively, and takes their
negative remainders repeatedly \cite{BasuPollackRoy2006}.

The subrings $\mathcal{R}$ of $\mathcal{F}$ that we need in this work are 
\begin{enumerate}
\item the ring of real rational functions with no poles on $\R$, denoted by $\mathcal{P}$, and
\item  the ring of real-valued, real analytic, $2\pi$-periodic functions on $\R$, denoted by $\mathcal{C}$.
\end{enumerate}
We show in Section~\ref{section-Two Euclidean Chains} that a stable polynomial $s$ of degree $d$, together with some $n\geq d$, gives a Euclidean chain $R_0, R_1, \ldots, R_{M} \in \mathcal{P}[D]$ of length $M=\min(d,n-d+1)$, whose remainders $r_1, \ldots, r_{M-1}$ are {\it positive} everywhere on $\R$. It is complete when $n\geq 2d-1$ and this is where this condition is needed in Theorem~\ref{MAIN THEOREM}. We then transform it into a chain $R^\theta_0, R^\theta_1, \ldots, R^\theta_{M}$ in $\mathcal{C}[D_\theta]$, whose remainders $r^\theta_1, \ldots, r^\theta_{M-1}$ are also positive on $\R$. The reason for the latter transformation and why we need the remainders to be positive on $\R$ (not just non-zero), is so that we can apply Lemma~\ref{2026-11-26-lem-comparison} to it.

\subsection{A Condition for Producing Chains and a Formula for the Remainders}
\label{subsection-condition}

For monic $R_0, R_1 \in \mathcal{R}[D]$ of degrees $d$ and $d-1$, we want to know when they produce a chain of a given length $M\leq d$, in particular a complete chain, with all remainders positive everywhere.
By definition, $R_2, \ldots, R_{M}$ exist if and only if $r_1,\ldots,r_{M-1}$ vanish nowhere on $\R$. To decide when this happens, we derive a formula for $r_j(t)$. We need some notation. For $P \in \mathcal{R}[D]$ and any $1 \leq a \leq b$, we define $E_{a,b} (P)$ to be the following vector of length $2a$:
\begin{equation*}
    E_{a,b} (P) \Def \begin{pmatrix}
        \operatorname{coeff}_{b+a-1} P \\
        \operatorname{coeff}_{b+a-2} P \\
        \ldots \\
        \operatorname{coeff}_{b-a} P
    \end{pmatrix}.
\end{equation*}
Now for two operators $P_1, P_2$, we define $\Delta_{a,b} (P_1, P_2)$ to be the following $2a \times 2a$ determinant
\begin{equation*}
    \Delta_{a,b} (P_1, P_2) \Def \det \big(
        E_{a,b} (D^{a-1} \cdot P_1) \mid \ldots \mid E_{a,b} (P_1) \mid E_{a,b} (D^{a-1} \cdot P_2) \mid \ldots \mid E_{a,b} (P_2) \big),
\end{equation*}
where we set $\Delta_{0,b}(P_1, P_2) \Def 1$. Determinants of this type are the analogues, for differential operators, of the subresultants of two polynomials \cite{Collins1967,BrownTraub1971}. Subresultants of differential operators and of Ore polynomials are studied in \cite{Chardin1991,Li1996, Li1998}. The next lemma shows that $\Delta_{a,b}$ is an {\it invariant} of weight $a$. 
\begin{lemma}
    \label{lem:Delta-pair-change}
    For any $2 \times 2$ matrix $M$ over $\mathcal{R}$ and any $P_1, P_2 \in \mathcal{R}[D]$,  we have
    \begin{equation*}
        \Delta_{a,b}(M_{1,1}P_1 + M_{1,2}P_2, M_{2,1}P_1 + M_{2,2}P_2) = (\det M)^a \Delta_{a,b}(P_1, P_2).
    \end{equation*}
\end{lemma}

\begin{proof}
Put $\Tilde{P_l}=M_{l,1}P_1+M_{l,2}P_2$ for $l = 1, 2$.  For $0\le s<a$, Lemma~\ref{2026-12-03-lem} gives
\[
 D^s \cdot \Tilde{P_l}
 =\sum_{h=0}^s\binom{s}{h}
    (M_{l,1}^{(s-h)}D^h \cdot P_1 + M_{l,2}^{(s-h)}D^h \cdot P_2).
\]
So we have
\begin{equation}
    \label{2026-11-13-eq1}
     \bigl(E_{a,b}(D^s \cdot \Tilde{P_1})\mid E_{a,b}(D^s \cdot \Tilde{P_2})\bigr)
 =\sum_{h=0}^s \binom{s}{h} \bigl(E_{a,b}(D^h \cdot P_1)\mid E_{a,b}(D^h \cdot P_2)\bigr)
       \big(M^{(s-h)}\big)^T.
\end{equation}
Define the $2a \times 2a$ block matrix $T$ in terms of the $2 \times 2$ blocks:
\begin{equation*}
    T_{h,s} \Def 
    \left\{
    \begin{array}{ll}
        \binom{s}{h} (M^{(s-h)})^T & h \leq s, \\[0.1cm]
        0 & h > s,
    \end{array}
    \right.
\end{equation*}
where $0 \leq h, s \leq a-1$.
Explicitly,
\begin{equation*}
    T =
\begin{pmatrix}
M^T&(M')^T&(M'')^T&\cdots&(M^{(a-1)})^T\\[2mm]
0&M^T&2(M')^T&\cdots&(a-1)(M^{(a-2)})^T\\[2mm]
0&0&M^T&\cdots&\binom{a-1}{2}(M^{(a-3)})^T\\
\vdots&\vdots&\vdots&\ddots&\vdots\\
0&0&0&\cdots&M^T
    \end{pmatrix},
\end{equation*}
so $T$ is a block upper-triangular matrix, with determinant $(\det M)^a$. Moreover, if we let
\begin{align*}
    &  N \Def \bigl(E_{a,b}(P_1)\mid E_{a,b}(P_2)\mid \ldots \mid E_{a,b}(D^{a-1} \cdot P_1)\mid E_{a,b}(D^{a-1} \cdot P_2)\bigr) \text{, and} \\
    &\Tilde{N} \Def \bigl(E_{a,b}( \Tilde{P_1})\mid E_{a,b}(\Tilde{P_2})\mid \ldots \mid E_{a,b}( D^{a-1} \cdot \Tilde{P_1})\mid E_{a,b}(D^{a-1} \cdot \Tilde{P_2})\bigr),
\end{align*}
then from \eqref{2026-11-13-eq1} we have
\begin{align*}
    \Tilde{N} = NT.
\end{align*}

By definition of $\Delta_{a,b}$, there is some $e \in \N$, such that 
$$
\Delta_{a,b}(P_1, P_2) = (-1)^e \det N \,\, \mbox{ and } \,\, \Delta_{a,b}(\Tilde{P_1}, \Tilde{P_2}) = (-1)^e \det \Tilde{N}.
$$
 Therefore,
\begin{align*}
    \Delta_{a,b}(\Tilde{P_1}, \Tilde{P_2}) = (-1)^e \det \Tilde{N} = (-1)^e \det N \det T = (\det M)^a \Delta_{a,b}(P_1, P_2).
\end{align*}
This proves the lemma.
\end{proof}

The following lemma describes the main property of $\Delta_{a,b}$ that we need. It is the analogue of the classical relation between the subresultants of consecutive terms of a polynomial remainder sequence (\cite{BrownTraub1971}, also compare \cite[Theorem~1.3.7]{Li1996}). 
\begin{lemma}
    \label{lem:Delta-division}
    Let $R_0,R_1$ be as above, let $1 \leq k \leq d-1$ and $1 \leq j \leq d-k+1$, and assume that $R_0, \ldots, R_k$ are defined in the Euclidean chain produced by $R_0$ and $R_1$. Let $\alpha_k$, $X_k$ and $r_k$ be as in Subsection~\ref{subsection-euclid}. Then we have
    \begin{equation}
    \label{2026-11-13-eq5}
        \Delta_{j, d-k+1} ( R_{k-1}, R_k ) = \Delta_{j-1, d-k}(R_k, -X_k),
    \end{equation}
    and
    \begin{equation}
        \label{2026-11-13-eq4}
        \Delta_{2,d-k+1}(R_{k-1}, R_k) = -r_k.
    \end{equation}
    Moreover, if $R_{k+1}$ is defined, then we have
    \begin{equation}
        \label{2026-11-13-eq3}
        \Delta_{j, d-k+1} ( R_{k-1}, R_k ) = (-r_k)^{j-1} \Delta_{j-1, d-k}(R_k, R_{k+1}).
    \end{equation}
\end{lemma}

\begin{proof}
By definition, $\Delta_{j, d-k+1} ( R_{k-1}, R_k )$ is the determinant of the following $2j \times 2j$ matrix:
\begin{equation*}
    \begin{pmatrix}
        E_{j,d-k+1} (D^{j-1} \cdot R_{k-1}) \mid \ldots \mid E_{j,d-k+1} (R_{k-1}) \mid E_{j,d-k+1} (D^{j-1} \cdot R_k) \mid \ldots \mid E_{j,d-k+1} (R_k)
    \end{pmatrix}.
\end{equation*}
For $j=1$, it becomes
\begin{align}
\label{2026-12-03-det}
 \begin{pmatrix}
  1&0\\
  \operatorname{coeff}_{d-k}R_{k-1}&1
 \end{pmatrix},
\end{align}
so both sides equal $1$.

Suppose $j\ge2$. In the matrix defining
$\Delta_{j,d-k+1}(R_{k-1},R_k)$, the first row records the coefficients in front of
$D^{d-k+j}$ of the operators $D^{j-1} \cdot R_{k-1},  \ldots, R_{k-1}, D^{j-1} \cdot R_k, \ldots, R_k$. Its only nonzero entry is the leading coefficient $1$
of $D^{j-1} \cdot R_{k-1}$, in the first column. So we can delete the first row and the first column, and $\Delta_{j, d-k+1} ( R_{k-1}, R_k )$ equals the determinant of the following matrix
\begin{equation*}
        \begin{pmatrix}
        E' (D^{j-2} \cdot R_{k-1}) \mid \ldots \mid E' (R_{k-1}) \mid E' (D^{j-1} \cdot R_k) \mid \ldots \mid E' (R_k)
    \end{pmatrix},
\end{equation*}
where
\begin{equation*}
    E'(P) \Def \begin{pmatrix}
        \operatorname{coeff}_{d-k+j-1} P \\
        \operatorname{coeff}_{d-k+j-2} P \\
        \ldots \\
        \operatorname{coeff}_{d-k-j+1} P
    \end{pmatrix}.
\end{equation*}
For $0\le s\le j-2$, multiply from the left both sides of the formula $R_{k-1} = (D + \alpha_k) \cdot R_k - X_k$ by $D^s$ and using Lemma~\ref{2026-12-03-lem}, we get
\[
 D^s \cdot R_{k-1}
 =D^{s+1} \cdot R_k
  +\sum_{h=0}^s\binom{s}{h}\alpha_k^{(s-h)}D^h \cdot R_k
  +D^s \cdot (-X_k).
\]
The determinant remains unchanged after subtracting the above linear combination of $D^{s+1} \cdot R_k$ and $D^h \cdot R_k$, $h=0,\ldots, s$, from the
column corresponding to $D^s \cdot R_{k-1}$. Doing this for all $0\le s\le j-2$, shows that $\Delta_{j, d-k+1} ( R_{k-1}, R_k )$ is equal to the determinant of the matrix
\begin{equation*}
            \begin{pmatrix}
        E' (D^{j-2} \cdot (-X_k)) \mid \ldots \mid E' (-X_k) \mid E' (D^{j-1} \cdot R_k) \mid \ldots \mid E' (R_k)
    \end{pmatrix}.
\end{equation*}

The first row records the coefficients in front of $D^{d-k+j-1}$ of the operators  $D^{j-2} \cdot (-X_k), \ldots, -X_k$, $D^{j-1} \cdot R_k, \ldots, R_k$. But the operators in all columns have degree less than $d-k+j-1$, except the column coming from $D^{j-1} \cdot R_k$. Since $D^{j-1} \cdot R_k$ is monic, it follows that the only nonzero entry in the first row is $1$ at the $j$-th column. Hence $\Delta_{j, d-k+1} ( R_{k-1}, R_k )$ equals $(-1)^{j+1}$ times the determinant of the matrix
\begin{equation*}
            \begin{pmatrix}
        E^{''} (D^{j-2} \cdot (-X_k)) \mid \ldots \mid E^{''} (-X_k) \mid E^{''} (D^{j-2} \cdot R_k) \mid \ldots \mid E^{''} (R_k)
    \end{pmatrix},
\end{equation*}
where
\begin{equation*}
    E^{''}(P) \Def \begin{pmatrix}
        \operatorname{coeff}_{d-k+j-2} P \\
        \operatorname{coeff}_{d-k+j-3} P \\
        \ldots \\
        \operatorname{coeff}_{d-k-j+1} P
    \end{pmatrix}.
\end{equation*}

The columns in this matrix come from the $j-1$ operators
$D^{j-2}\cdot(-X_k),\ldots,-X_k$, followed by the $j-1$ operators $D^{j-2}\cdot R_k,\ldots,R_k$. Interchanging these two blocks contributes a multiple of $(-1)^{(j-1)^2}$ to the determinant. The two sign multiples cancel, since $(-1)^{(j+1)} \cdot (-1)^{(j-1)^2} = 1$. We also have $E^{''} = E_{j-1,d-k}$. Consequently, $\Delta_{j,d-k+1}(R_{k-1},R_k)$ is the determinant of
\begin{equation*}
    \begin{pmatrix}
        E_{j-1,d-k} (D^{j-2} \cdot R_k) \mid \ldots \mid E_{j-1,d-k} (R_k) \mid
        E_{j-1,d-k} (D^{j-2} \cdot (-X_k)) \mid \ldots \mid E_{j-1,d-k} (-X_k)
    \end{pmatrix}.
\end{equation*}
This is exactly $\Delta_{j-1,d-k}(R_k,-X_k)$, establishing \eqref{2026-11-13-eq5}. 

In particular, when $j = 2$, we have 
 \begin{align*}
 \Delta_{2,d-k+1}(R_{k-1},R_k)
 &=\Delta_{1,d-k}(R_k,-X_k) 
= \det   \begin{pmatrix}
  1&0\\
  \operatorname{coeff}_{d-k-1} R_k &\operatorname{coeff}_{d-k-1}(-X_k)
 \end{pmatrix} \\
 &= \operatorname{coeff}_{d-k-1}(-X_k) = - r_k,
 \end{align*}
where the last equality follows from the definition of $r_k$. This establishes \eqref{2026-11-13-eq4}.

When $R_{k+1}$ is defined,  we have that $r_k$ vanishes nowhere on $\R$ and $X_k = r_k R_{k+1}$. 
Using \eqref{2026-11-13-eq5} and applying Lemma~\ref{lem:Delta-pair-change} with the matrix $M=\operatorname{diag}(1,-r_k)$, gives
\begin{align*}
 \Delta_{j, d-k+1} ( R_{k-1}, R_k ) &=
\Delta_{j-1,d-k}(R_k,-X_k)
=\Delta_{j-1,d-k}(R_k,-r_kR_{k+1}) \\
& =(-r_k)^{j-1}\Delta_{j-1,d-k}(R_k,R_{k+1}).
\end{align*}
This concludes the proof of the lemma.
\end{proof}

In the following sections of this paper we consider mostly the determinant $\Delta_{a,d}(R_0, R_1)$. So, we introduce the shorthand notation
$$
\Delta_{a} \Def \Delta_{a,d}(R_0, R_1), \,\,\, \mbox{ for }  0 \le a \le d
$$
with $\Delta_0=1$. Note that \eqref{2026-12-03-det} shows that $\Delta_1 = 1$.
\begin{corollary}
    \label{2026-11-11-cor1}
    Let $R_0,R_1\in\mathcal R[D]$ be monic of degrees $d$ and $d-1$, respectively. 
    \begin{enumerate}[label=(\roman*), ref=\roman*]
        \item \label{2026-11-11-cor1-item1} If  $R_0, \ldots, R_{j-1}$ are defined in the Euclidean chain, for some $1 \leq j \leq d$, then
        \begin{equation*}
            \Delta_{j} = (-1)^{j(j-1)/2} \prod_{k=1}^{j-1} r_k^{j-k}.
        \end{equation*}
        \item \label{2026-11-11-cor1-item2} If $R_0, \ldots, R_j$ are defined in the Euclidean chain, for some $1 \leq j \leq d-1$, then
        \begin{equation*}
            r_j = -  \Delta_{j-1} \Delta_{j+1} / \Delta_{j}^2.
        \end{equation*}
        \item \label{2026-11-11-cor1-item3} The operators $R_0$ and $R_1$ produce a Euclidean chain $R_0,\ldots,R_M$, for some $1 \le M \le d$, whose remainders $r_1,\ldots,r_{M-1}$ are positive everywhere on $\R$, if and only if
        \begin{equation}
            \label{2026-11-13-eq7}
            (-1)^{j(j-1)/2}\Delta_{j}(t) > 0, \,\,\, \mbox{ for all $j = 1, \ldots, M$ and all $t \in \R$}.
        \end{equation} 
    \end{enumerate}
\end{corollary}

\begin{proof}
\textup{(i)}
For $j=1$, the identity is trivial from \eqref{2026-12-03-det}. 
Let $j\geq 2$. Since $R_2,\ldots,R_{j-1}$ are defined, we can repeatedly apply \eqref{2026-11-13-eq3} with $k=1, \ldots, j-2$:
\begin{align*}
   \Delta_j = \Delta_{j,d}(R_0, R_1) &= (-r_1)^{j-1} \Delta_{j-1, d-1}(R_1, R_2) \\
    &= (-r_1)^{j-1}(-r_2)^{j-2} \Delta_{j-2, d-2}(R_2, R_3) \\
    & \cdots \\
    &= \bigg(\prod_{k=1}^{j-2}(-r_k)^{j-k}\bigg)
 \Delta_{2,d-j+2}(R_{j-2},R_{j-1}) \\
 &= \prod_{k=1}^{j-1}(-r_k)^{j-k},
\end{align*}
where the last equality follows from \eqref{2026-11-13-eq4} with $k = j-1$. This proves (\ref{2026-11-11-cor1-item1}).

\smallskip
\textup{(ii)} Since $R_0, \ldots, R_j$ are defined, $r_1,\ldots,r_{j-1}$ vanish nowhere on $\R$. Thus (\ref{2026-11-11-cor1-item1}) gives that $\Delta_0, \Delta_1, \ldots, \Delta_j$ do not vanish (recall $\Delta_0=1$ by definition). 
For $j=1$, we have $ \Delta_{0}\Delta_{2}=-r_1\Delta_1^2$, since $\Delta_0=\Delta_1=1$ and $\Delta_{2}=-r_1$, by (\ref{2026-11-11-cor1-item1}). For $2 \le j \le d-1$,  applying (\ref{2026-11-11-cor1-item1}) for indices $j-1,j,j+1$, gives
\[
 \Delta_{j-1}\Delta_{j+1}=-r_j\Delta_j^2.
\]
Since $\Delta_j$ vanishes nowhere, dividing by $\Delta_j^2$ gives the formula in (\ref{2026-11-11-cor1-item2}).

\smallskip
\textup{(iii)} If $R_0,\ldots,R_M$ are defined and $r_1,\ldots,r_{M-1}$ are positive everywhere on $\R$, then (\ref{2026-11-11-cor1-item1}) implies \eqref{2026-11-13-eq7}.

Conversely, suppose \eqref{2026-11-13-eq7} holds. It also holds for $j=0$, since $\Delta_0=1$.
We construct the chain inductively. Initially we have $R_0$ and $R_1$. At each step $j = 1, \ldots M-1$, suppose we constructed $R_0, \ldots, R_j$ for some $1\leq j\leq M-1$, with remainders $r_1,\ldots,r_{j-1}$ positive everywhere.
We need to construct $r_j$ and $R_{j+1}$ for the induction step.
Part (\ref{2026-11-11-cor1-item2}) applies at this stage and gives
\[
 r_j(t)=-\frac{\Delta_{j-1}(t)\Delta_{j+1}(t)}{\Delta_j^2(t)} = \frac{
  \bigl((-1)^{(j-1)(j-2)/2}\Delta_{j-1}(t)\bigr)
  \bigl((-1)^{j(j+1)/2}\Delta_{j+1}(t)\bigr)
 }{\Delta_j^2(t)}>0,
\]
since $(-1)^{(j-1)(j-2)/2} (-1)^{j(j+1)/2} = -1$.
Thus $r_j$ is positive on $\mathbb R$, hence a unit of $\mathcal R$, and we may define
$R_{j+1}=r_j^{-1}X_j.$
This completes the induction, which ends when $R_M$ has been constructed, and proves (\ref{2026-11-11-cor1-item3}).
\end{proof}

\section{The Operator $\mathcal{B}$ and its Action on $U$}
\label{section-the operator B and its action on U}

\subsection{$\mathcal{B}$ and Stable Polynomials}
For the rest of this paper, $U$ denotes a homogeneous polynomial of degree $n \ge d$ over $\R^2$. Consider the real polynomial $f$ of degree at most $n$ and the analytic periodic function $g$ on $\R$, with period $2\pi$, defined by
\begin{equation}
   \label{2026-11-02-eq2}
   f(t) := U(1,t) \,\,\, \mbox{ and } \,\,\,     g(\theta) := U(\cos \theta, \sin \theta).
\end{equation}
Thus, for $x \not= 0$, we have
\begin{equation*}
%   \label{2026-12-04-eq2}
x^n f(y/x) = U(x, y) = U(r \cos \theta, r \sin \theta) = r^n g(\theta),
\end{equation*}
where $x = r \cos \theta$ and $y = r \sin \theta$ are the polar coordinates of $(x,y)$.

Recall the operator $\mathcal{B}$ defined in  \eqref{2026-12-04-B}. 
It corresponds to a unique stable polynomial, up to a nonzero constant. To see that define the homogeneous polynomial of degree $d$
\begin{equation*}
b(x,y)\Def\frac1{2^d}
\prod_{j=1}^{d}\bigl((x-iy)+\beta_j(x+iy)\bigr)
\end{equation*}
and note that $\mathcal{B} = b(\partial_x, \partial_y)$. Consider the polynomial
\begin{equation*}
s(t) \Def b(-t,1)
=\frac{(-1)^d}{2^d}
\prod_{j=1}^{d}
\bigl((1+\beta_j)t+i(1-\beta_j)\bigr).
\end{equation*}
Its zeros are $-i(1-\beta_j)/(1+\beta_j)$, for $1 \leq j \leq d$. Since $\varphi(z) \Def -i(1-z)/(1+z)$ is a M\"obius map that maps the open unit disk onto the lower half plane, it follows that $s(t)$ is stable. Conversely, given a  stable polynomial of degree $d$ with zeros $\zeta_1, \ldots, \zeta_d$, we can form the operator $\mathcal{B}$, with $\beta_j = \varphi^{-1}(\zeta_j)$.

\subsection{$\mathcal{B}U$ in Affine Coordinates}
 We use $s(t)$ and $n \ge d$ to define the monic operator 
\begin{equation}
    \label{2026-11-06-eq1}
    \Tilde{\mathcal{B}}(t) \Def \sum_{j=0}^d (-1)^j {n-d+j \choose j} \frac{s^{(j)}(t)}{s(t)} D^{d-j},
\end{equation}
where $D = d/dt$. Since $s$ has no real zeros, the coefficients of $\Tilde{\mathcal{B}}$ have no poles on $\R$.

\begin{lemma}
    \label{lem:affine}
    Let $I \subseteq \R$ be an open interval and let $f: I \to \R$ be analytic. At $(x,y) \in \R^2$, where $x \neq 0$ and $y/x \in I$, we have
    \begin{equation}
        \label{2026-11-04-eq2}
        \mathcal{B} (x^n f(y/x)) = x^{n-d} s(y/x) \Tilde{\mathcal{B}}(y/x) f(y/x).
    \end{equation}
\end{lemma}

\begin{proof}
Let $(x,y) \in \R^2$, with $x \neq 0$ and $y/x \in I$.
For an integer $k$, we have
\begin{equation*}
    \partial_y\big[x^kf(y/x)\big]=x^{k-1}f'(y/x) \,\,\, \mbox{ and } \,\,\, \partial_x\big[x^kf(y/x)\big]=x^{k-1}\big(kf(y/x)-(y/x)f'(y/x)\big).
\end{equation*}
Hence each of $\partial_x$, $\partial_y$, and therefore each factor $\partial_z+\beta_j\partial_{\overline z}$ of $\mathcal{B}$, maps a function of the form $x^kf(y/x)$ to $x^{k-1}Q(y/x)f(y/x)$, for some differential operator $Q(t)$ of degree at most one, with polynomial coefficients which do not depend on $f$. Applying the $d$ factors in $\mathcal B$, we get
\begin{equation*}
    \mathcal B(x^nf(y/x))=x^{n-d}L(y/x)f(y/x),
\end{equation*}
where $L$ is some operator of degree at most $d$ with polynomial coefficients which does not depend on $f$. Thus it suffices to show that
\begin{equation*}
    L(t) = s(t)\Tilde{\mathcal B}(t)=\sum_{j=0}^d(-1)^j {n-d+j \choose j} s^{(j)}(t)D^{d-j}.
\end{equation*}

Consider first $f(t)=(t-\lambda)^n$ for $\lambda\in\R$. Then $x^nf(y/x)=(y-\lambda x)^n$. A first order operator $a\partial_x+c\partial_y$ with constant coefficients maps $(y-\lambda x)^n$ to $(c-\lambda a)n(y-\lambda x)^{n-1}$. Since $\mathcal B=b(\partial_x,\partial_y)$ is a product of $d$ such operators, we have
\begin{equation*}
    \mathcal B(y-\lambda x)^n=b(-\lambda,1)\frac{n!}{(n-d)!}(y-\lambda x)^{n-d}=x^{n-d}\,s(\lambda)\frac{n!}{(n-d)!}(y/x-\lambda)^{n-d}.
\end{equation*}
So 
$$
L(t)f(t)=s(\lambda)\frac{n!}{(n-d)!}(t-\lambda)^{n-d}.
$$ 
On the other hand, $D^{d-j}f(t)=(n!/(n-d+j)!)(t-\lambda)^{n-d+j}$, so
\begin{align*}
    s(t)\Tilde{\mathcal B}(t)f(t)&=\sum_{j=0}^d(-1)^j{n-d+j \choose j}s^{(j)}(t) \frac{n!}{(n-d+j)!}(t-\lambda)^{n-d+j} \\
    &= \frac{n!}{(n-d)!}(t-\lambda)^{n-d}\sum_{j=0}^d\frac{s^{(j)}(t)}{j!}(\lambda-t)^j=\frac{n!}{(n-d)!}(t-\lambda)^{n-d}s(\lambda).
\end{align*}
Hence $(L-s\Tilde{\mathcal B})f\equiv0$ for every $f(t)=(t-\lambda)^n$, $\lambda\in\R$.

The polynomials $(t-\lambda)^n$, $\lambda\in\R$, span the space of all polynomials of degree at most $n$. So $(L-s\Tilde{\mathcal B})f=0$ for every polynomial $f$ of degree at most $n$. Write $L-s\Tilde{\mathcal B}=\sum_{k=0}^dc_kD^k$. For $t_0\in I$ and $0\leq k\leq d \leq n$, applying $L-s\Tilde{\mathcal B}$ to $(t-t_0)^k$ and evaluating at $t_0$ gives $k!\,c_k(t_0)=0$. Hence $L=s\Tilde{\mathcal B}$.
\end{proof}

The coefficients of $\Tilde{\mathcal{B}}(t)$ at $D^d$ and $D^{d-1}$ are 1 and $-(n-d+1)s'(t)/s(t)$ respectively. Let
\begin{equation}
    \label{2026-11-19-eq3}
    R_0(t) \Def \operatorname {Re}\Tilde{\mathcal{B}}(t), \;
    C(t) \Def -(n-d+1) \operatorname {Im}\frac{s'(t)}{s(t)} \text{, and }
    R_1(t) \Def \frac{1}{C(t)} \operatorname{Im} \Tilde{\mathcal{B}}(t).
\end{equation}
By \eqref{2026-11-02-eq1}, $C(t) > 0$ for all $t \in \R$. It follows that $R_0, R_1$ are monic operators in $\mathcal{P}[D]$ of degrees $d$ and $d-1$ respectively, and
\begin{equation}
    \label{2026-11-04-eq1}
    \Tilde{\mathcal{B}}(t) = R_0(t) + iC(t) R_1(t).
\end{equation}
In Section~\ref{section-Two Euclidean Chains}, we use $R_0$ and $R_1$ to produce an Euclidean chain with positive remainders.

\subsection{$\mathcal{B}U$ in Polar Coordinates}

Write the homogeneous polynomial $U$ in polar coordinates, 
$$
U(r\cos\theta, r\sin\theta) = r^ng(\theta), 
$$
where $g$ is the real analytic $2\pi$-periodic function defined in \eqref{2026-11-02-eq2}.
We can apply $\mathcal{B}$ to $U(r\cos\theta, r\sin\theta)$ by expressing $\mathcal{B}$ in polar coordinates. Recall that (\cite[Exercise~7, p.~72]{BrownChurchill2009})
\begin{equation*}
    \partial_x = \cos \theta \partial_r - \frac{\sin \theta}{r} \partial_\theta \,\,\, \text{ and } \,\,\, \partial_y =  \sin \theta \partial_r + \frac{\cos \theta}{r} \partial_\theta.
\end{equation*}
Then we have
\begin{equation*}
    \partial_{z} = \frac{e^{-i\theta}}{2} \bigg( \partial_r - \frac{i}{r} \partial_\theta \bigg) \,\,\,  \text{ and } \,\,\, \partial_{\overline{z}} = \frac{ e^{i\theta}}{2}\bigg( \partial_r + \frac{i}{r} \partial_\theta \bigg)
\end{equation*}
and hence, for each $j$,
\begin{equation}
\label{2026-12-04-formula}
    \partial_z+\beta_j\partial_{\overline z} = \frac{e^{-i\theta}}{2}  \bigg( (1 + \beta_j e^{2i\theta}) \partial_r -\frac{i}{r} (1 - \beta_j e^{2i\theta}) \partial_\theta    \bigg).
\end{equation}
The operator $\mathcal B$ is the composition of these $d$ first order operators.

\begin{lemma}
    \label{lem:polar}
    Let $n\geq d$ be an integer and let $g : \R \to \R$ be a $2\pi$-periodic analytic function. Then for every $r > 0$, we have
    \begin{equation}
        \label{2026-12-04-eq1}
        \mathcal{B}(r^n g(\theta)) = r^{n-d} \sum_{j=0}^d a_j(\theta)g^{(j)}(\theta),
    \end{equation}
    where $a_j(\theta)$ are $2\pi$-periodic complex valued analytic functions which depend on $n$ and $\beta_1,\ldots,\beta_d$, but not on $g$, and
    \begin{equation*}
        a_d(\theta)=
\bigg(-\frac i2\bigg)^d
e^{-id\theta}
\prod_{j=1}^{d}(1-\beta_j e^{2i\theta}) = b(-\sin \theta, \cos \theta).
    \end{equation*}
\end{lemma}

\begin{proof}
For an integer $k$,  formula \eqref{2026-12-04-formula} gives
\begin{equation*}
    (\partial_z+\beta_j\partial_{\overline z})\big(r^kg(\theta)\big)=r^{k-1}\,\frac{e^{-i\theta}}{2}\big((1+\beta_j e^{2i\theta})\,k\,g(\theta)-i(1-\beta_j e^{2i\theta})\,g'(\theta)\big).
\end{equation*}
So each factor of $\mathcal B$ maps $r^kg(\theta)$ to $r^{k-1}$ times a degree one differential operator applied to $g$, whose coefficients are trigonometric polynomials which do not depend on $g$ and $r$. Note that these coefficients are analytic and $2\pi$-periodic. By induction, applying the $d$ factors to $r^ng(\theta)$ then gives \eqref{2026-12-04-eq1} with analytic $2\pi$-periodic coefficients $a_j$. The derivative $g^{(d)}$ appears only when the term containing $g'$ is taken in each of the $d$ steps, so
\begin{equation}
\label{2026-12-04-a_d}
    a_d(\theta)=\prod_{j=1}^d\frac{e^{-i\theta}}{2}\,(-i)\big(1-\beta_je^{2i\theta}\big)=\Big(-\frac i2\Big)^de^{-id\theta}\prod_{j=1}^d\big(1-\beta_je^{2i\theta}\big).
\end{equation}
Finally, $-\sin\theta-i\cos\theta=-ie^{-i\theta}$ and $-\sin\theta+i\cos\theta=ie^{i\theta}$, so each factor of $b(-\sin\theta,\cos\theta)$ equals $\frac12\big(-ie^{-i\theta}+i\beta_je^{i\theta}\big)=-\frac i2e^{-i\theta}(1-\beta_je^{2i\theta})$. Hence $a_d(\theta)=b(-\sin\theta,\cos\theta)$.
\end{proof}

\begin{equation*}
    \mbox{Since $\abs{\beta_j} < 1$, $a_d(\theta)$ never vanishes.}
\end{equation*}
Let $D_\theta \Def d/d\theta$, and define
\begin{equation*}
    \Tilde{\mathcal{B}}^\theta(\theta) \Def \sum_{j=0}^d \frac{a_j(\theta)}{a_d(\theta)}D^j_\theta.
\end{equation*}
Its coefficients are analytic $2\pi$-periodic functions from $\R$ to $\C$, and they are rational functions of 
$e^{i\theta}$. In the rest of the paper, the upper script $\theta$, as in $ \Tilde{\mathcal{B}}^\theta$, and the lower script $\theta$, as in $D_\theta$, is just a notation and should not be confused with the variable $\theta$.  We write \eqref{2026-12-04-eq1} as
\begin{equation}
    \label{2026-11-06-eq2}
    \mathcal{B}(r^n g(\theta)) = r^{n-d} a_d(\theta) \Tilde{\mathcal{B}}^\theta(\theta) g(\theta).
\end{equation}
It is an analogue of \eqref{2026-11-04-eq2}. The operator $\Tilde{\mathcal{B}}^\theta(\theta)$ is essentially $\Tilde{\mathcal{B}}(t)$ in polar coordinates. 
Therefore, on the unit circle, we have 
\begin{align*}
   \operatorname{wind}(\mathcal{B}U) &= \operatorname{wind}\left(\mathcal{B} U\big|_{r=1}\right) = \operatorname{wind} ( a_d(\theta)  \Tilde{\mathcal{B}}^\theta(\theta) g(\theta) ) 
   = \operatorname{wind}(a_d(\theta)) + \operatorname{wind} (\Tilde{\mathcal{B}}^\theta(\theta) g(\theta) ),
\end{align*}
provided that $\mathcal{B}U$ is nonzero on the unit circle.
For $\operatorname{wind}(a_d(\theta))$, consider the meromorphic function
\begin{equation*}
    z\mapsto\left(-\frac i2\right)^d
z^{-d}
\prod_{j=1}^{d}(1-\beta_j z^2).
\end{equation*}
It has no zeros in the unit disk and it has a pole of order $d$ at 0. Since replacing $z$ in the function by $e^{i\theta}$ gives $a_d(\theta)$, it follows from the argument principle that $\operatorname{wind}(a_d(\theta)) = -d$.
Therefore by \eqref{2026-12-07-eq1}, we have
\begin{align*}
  \operatorname{ind}(\mathcal{B}U) = \operatorname{wind}(\mathcal{B}U) = -d + \operatorname{wind} (\Tilde{\mathcal{B}}^\theta(\theta) g(\theta) ).
\end{align*}

The main task for the rest of the paper is to bound $\operatorname{wind} (\Tilde{\mathcal{B}}^\theta g )$ from below. We want to decompose $\Tilde{\mathcal{B}}^\theta(\theta)$ into a form similar to \eqref{2026-11-04-eq1}, that is, we want monic $R^\theta_0, R^\theta_1 \in \mathcal{C}[D_\theta]$ with degrees $d$ and $d-1$, together with positive $C^\theta \in \mathcal{C}$, such that
\begin{equation}
\label{2026-11-26-eq8}
    \Tilde{\mathcal{B}}^\theta(\theta) = R^\theta_0(\theta) + i C^\theta(\theta) R^\theta_1(\theta).
\end{equation}
By definition, $\Tilde{\mathcal{B}}^\theta$ is already monic, so we just take 
$$
R^\theta_0 := \operatorname {Re} \Tilde{\mathcal{B}}^\theta.
$$ 
We need to check that the leading coefficient of $\operatorname{Im} \Tilde{\mathcal{B}}^\theta$ is positive, so that we can take $C^\theta$ to be the leading coefficient and define 
$$
R^\theta_1 := (C^{\theta})^{-1} \operatorname{Im} \Tilde{\mathcal{B}}^\theta.
$$
\begin{lemma}
\label{2026-12-04-lem}
 The leading coefficient of $\operatorname{Im} \Tilde{\mathcal{B}}^\theta$ is
\begin{equation}
\label{2026-12-04-C}
    C^\theta(\theta) = (n-d+1) \sum_{j=1}^d \frac{1-\abs{\beta_j}^2}{\abs{1-\beta_j e^{2i\theta}}^2} >0.
\end{equation}
For any $g(\theta) \in \mathcal{C}$, we have
\begin{align}
\label{2026-12-04R0theta}
R_0^\theta(\theta)g(\theta) &= (\cos \theta)^{n-2d} R_0(\tan \theta) [(\cos \theta)^{-n} g(\theta)] \,\,\, \mbox{ and } \\
\label{2026-12-04R1theta}
R_1^\theta(\theta)g(\theta) &=  (\cos \theta)^{n-2(d-1)} R_1(\tan \theta)  [(\cos \theta)^{-n} g(\theta)].
\end{align}
The operators $R_0^\theta(\theta)$ and $R_1^\theta(\theta)$ are defined for every $\theta$.
\end{lemma}

\begin{proof}
We express $R_0^\theta, R_1^\theta$ and $C^\theta$ in terms of $R_0, R_1$ and $C$. Using $x = r\cos\theta$ and $y = r \sin \theta$, the equality $x^nf(y/x) = r^ng(\theta)$, for $x \not= 0$, becomes
\begin{equation*}
%    \label{2026-11-02-eq3}
    f(y/x) = f(\tan\theta) = (\cos\theta)^{-n} g(\theta).
\end{equation*}
When $t = y/x = \tan \theta$, by chain rule we have
\begin{equation*}
    D_\theta = \frac{d}{dt} \frac{dt}{d\theta} = \frac{1}{(\cos \theta)^2} D.
\end{equation*}
That is,
\begin{equation}
    \label{2026-11-05-eq1}
    D = (\cos \theta)^2 D_\theta.
\end{equation}

Substituting $t$ by $\tan \theta$ and $D$ into \eqref{2026-11-06-eq1}, we get
\begin{equation*}
    \Tilde{\mathcal{B}}(\tan \theta) = \sum_{j=0}^d (-1)^j  {n-d+j \choose j} \frac{s^{(j)}(\tan \theta)}{s(\tan \theta)} ((\cos \theta)^2\, D_\theta)^{d-j},
\end{equation*}
whenever $\tan \theta$ is defined.
%where, by induction on $e$ and the product rule, 
%\begin{equation*}
%    (\cos^2\theta\,D_\theta)^e=\cos^{2e}\theta\,D_\theta^e+\text{(terms with lower powers of $D_\theta$)}.
%\end{equation*}
The left hand side of \eqref{2026-11-04-eq2} becomes $\mathcal{B}(r^n g(\theta))$ and equating its right hand side with the right-hand side of \eqref{2026-11-06-eq2}, after substitution gives
\begin{equation}
\label{2026-12-04-ad}
    (r \cos \theta)^{n-d} s(\tan \theta) \Tilde{\mathcal{B}}(\tan \theta) [ (\cos \theta)^{-n} g(\theta)] =  r^{n-d} a_d(\theta) \Tilde{\mathcal{B}}^\theta(\theta) g(\theta),
\end{equation}
whenever $\tan \theta$ is defined. Since $b(x,y)$ is a homogeneous polynomial of degree $d$, we have
\begin{equation}
    \label{2026-11-06-eq6}
    (\cos \theta)^d s(\tan \theta) = (\cos \theta)^d b( -\tan \theta, 1) = b(-\sin \theta, \cos \theta) = a_d(\theta).
\end{equation}
Substitute $a_d(\theta)$ in \eqref{2026-12-04-ad} and divide both sides of the equation by $r^{n-d} (\cos \theta)^d s(\tan \theta)$. (We can do that since $r>0$ and $a_d(\theta)\neq0$.) This gives
\begin{equation*}
    (\cos \theta)^{n-2d} \Tilde{\mathcal{B}}(\tan \theta) [ (\cos \theta)^{-n} g(\theta) ] = \Tilde{\mathcal{B}}^\theta(\theta) g(\theta).
\end{equation*}
The left hand side of this identity is defined only when $\tan \theta$ is defined, but the right hand side is defined on $\R$. Since they are equal on a dense subset of $\R$, the left hand side can also be extended to $\R$. Substituting $ \Tilde{\mathcal{B}}(\tan \theta)$ using \eqref{2026-11-04-eq1} with $t$ replaced by $\tan \theta$, we get
\begin{align*}
    \Tilde{\mathcal{B}}^\theta(\theta) g(\theta) &= (\cos \theta)^{n-2d}  (R_0(\tan \theta) + iC(\tan \theta) R_1(\tan \theta) )  [ (\cos \theta)^{-n} g(\theta)] \\
    &= (\cos \theta)^{n-2d} R_0(\tan \theta) [(\cos \theta)^{-n} g(\theta)]
    + i (\cos \theta)^{n-2d}  C(\tan \theta)  R_1(\tan \theta)  [(\cos \theta)^{-n} g(\theta)].
\end{align*}
Since $R_0$, $R_1$ and $C$ have real coefficients, for real-valued $g$ the first term on the right hand side is real-valued, and the second term is $i$ times a real-valued function. Hence they are the real part and $i$ times the imaginary part of $\Tilde{\mathcal B}^\theta g$. As $(\operatorname{Re}\Tilde{\mathcal B}^\theta)g=\operatorname{Re}(\Tilde{\mathcal B}^\theta g)$ for real $g$, it follows that
\begin{equation*}
%    \label{2026-11-06-eq3}
    R_0^\theta(\theta)g(\theta) = (\operatorname {Re} \Tilde{\mathcal{B}}^\theta(\theta))g(\theta) = (\cos \theta)^{n-2d} R_0(\tan \theta) [(\cos \theta)^{-n} g(\theta)].
\end{equation*}
Next, since $R_1$ is monic of degree $d-1$, using \eqref{2026-11-05-eq1} gives
\begin{align*}
 (\cos \theta)^{n-2d}  &C(\tan \theta)    R_1(\tan \theta)  [(\cos \theta)^{-n} g(\theta)] \\
 &=C(\tan \theta)  \big( (\cos \theta)^{n-2} D_\theta^{d-1}[ (\cos \theta)^{-n} g(\theta)] 
 + \text{ terms with lower derivatives of } g(\theta) \big) \\
    &=  (\cos \theta)^{-2} C(\tan \theta) g^{(d-1)}(\theta) + \text{ terms with lower derivatives of } g(\theta).
\end{align*}
So the leading coefficient of $\operatorname{Im} \Tilde{\mathcal{B}}^\theta$ is
\begin{equation*}
    C^\theta(\theta) =  (\cos \theta)^{-2} C(\tan \theta),
\end{equation*}
and the operator 
\begin{equation*}
%     \label{2026-11-06-eq4}
 R_1^\theta(\theta)  g(\theta) = (\cos \theta)^{n-2(d-1)} R_1(\tan \theta)  [(\cos \theta)^{-n} g(\theta)]
\end{equation*}
is monic of degree $d-1$. 

We now show that $C^\theta$ is positive everywhere on $\R$. By definition of $C$, given in \eqref{2026-11-19-eq3}, we have
\begin{align*}
    C^\theta(\theta)
    &= -(n-d+1) (\cos \theta)^{-2} \operatorname{Im} \frac{s'(\tan \theta)}{s(\tan \theta)}.
\end{align*}
Using \eqref{2026-11-06-eq6}, we get
\begin{align*}
    \operatorname{ Im } \frac{a_d'(\theta)}{a_d(\theta)} &=  \operatorname{ Im } \frac{D_\theta ( (\cos \theta)^d s( \tan \theta ) )}{(\cos \theta)^d s( \tan \theta)} 
    =  \operatorname{ Im } \left( \frac{-d(\cos \theta)^{d-1} (\sin \theta) }{(\cos\theta)^d } + (\cos \theta)^{-2} \frac{s'(\tan \theta)}{ s( \tan \theta )} \right) \\
    &= (\cos \theta)^{-2}  \operatorname{ Im } \frac{s'(\tan \theta)}{ s( \tan \theta )}.
\end{align*}
Substituting into the formula for $C^\theta(\theta)$ leads to
\begin{align*}
    C^\theta(\theta) &= -(n-d+1) \operatorname{ Im } \frac{a_d'(\theta)}{a_d(\theta)}.
\end{align*}
A direct calculation, using \eqref{2026-12-04-a_d}, gives
\begin{align*}
    \frac{a_d'(\theta)}{a_d(\theta)} &= -id + \sum_{j=1}^d \frac{-2i \beta_j e^{2i\theta}}{1-\beta_j e^{2i\theta}} = -i\sum_{j=1}^d \left(  1 + \frac{2 \beta_j e^{2i\theta}}{1-\beta_j e^{2i\theta}} \right) = -i\sum_{j=1}^d \frac{1+ \beta_j e^{2i\theta}}{1-\beta_j e^{2i\theta}} \\
    &= -i\sum_{j=1}^d \frac{(1+ \beta_j e^{2i\theta}){(1-\bar{\beta}_j e^{-2i\theta})}}{\abs{1-\beta_j e^{2i\theta}}^2} = -i\sum_{j=1}^d \frac{1-\abs{\beta_j}^2 + (\beta_j e^{2i\theta} -{\bar{\beta}_j e^{-2i\theta}} )}{\abs{1-\beta_j e^{2i\theta}}^2}.
\end{align*}
Since $\beta_j e^{2i\theta} -{\bar{\beta}_j e^{-2i\theta}}$ is imaginary, we have
$$
\operatorname{ Im } \frac{a_d'(\theta)}{a_d(\theta)}=-\sum_{j=1}^d \frac{1-\abs{\beta_j}^2}{\abs{1-\beta_je^{2i\theta}}^2}
$$ 
and formula \eqref{2026-12-04-C} follows.  The fact that $C^\theta(\theta)>0$ everywhere, follows trivially, since $\beta_j \in \Disk$.
\end{proof}

To summarize, in this section, we used $\mathcal{B}$ (or equivalently, its corresponding stable polynomial $s(t)$) to define two operators $\Tilde{\mathcal{B}}(t), \Tilde{\mathcal{B}}^\theta(\theta)$ and derived their decompositions
\begin{align*}
    \Tilde{\mathcal{B}}(t) &= R_0(t) + iC(t)R_1(t), \,\, \mbox{ where } R_0, R_1 \in \mathcal{P}[D] \text{ and } C \in \mathcal{P}, \\
    \Tilde{\mathcal{B}}^\theta (\theta) &= R_0^\theta (\theta) + iC^\theta(\theta)R^\theta_1(\theta),  \,\, \mbox{ where } R_0^\theta, R_1^\theta \in \mathcal{C}[D_\theta] \text{ and } C^\theta \in \mathcal{C},
\end{align*}
such that $R_0, R^\theta_0$ are monic with degree $d$ and $R_1, R^\theta_1$ are monic with degree $d-1$. Their coefficients have no poles on $\R$, and $C, C^\theta$ are positive everywhere on $\R$. In the next section, we construct the Euclidean chains $R_2, \ldots, R_M \in \mathcal{P}[D]$ and $R_2^\theta, \ldots, R_M^\theta \in \mathcal{C}[D_\theta]$, where $M=\min(d,n-d+1)$, using the method described in Section~\ref{section-Differential Polynomial Ring and an Euclidean Algorithm}. When $n\geq2d-1$ the chains are complete.

%************************************************************************************************************************
\section{Two Euclidean Chains}
\label{section-Two Euclidean Chains}
%************************************************************************************************************************

\subsection{Euclidean Chain from $R_0$ and $R_1$}
\label{subsection-affinechain}
Let $R_0, R_1 \in \mathcal{P}[D]$ be as in \eqref{2026-11-19-eq3}, for a real homogeneous polynomial $U$ of degree $n\geq d$. The operators $R_0$ and $R_1$ are defined from the operator $\mathcal{B}$, which corresponds to a stable polynomial $s(t)$. Recall that $h = s_1/s_2$, with $s_1 = \operatorname{Re} s$ and $s_2 = \operatorname{Im} s$, and the matrix $H_j(t)$ as defined in \eqref{2026-11-17-eq4} and its determinant is $\tau_j(t)$. Since $\Tilde{\mathcal{B}}(t)$ in \eqref{2026-11-06-eq1} depends only on the ratios $s^{(j)}/s$, it does not change when $s$ is multiplied by a nonzero constant, hence neither do $R_0(t)$, $R_1(t)$ and $C(t)$. Thus we can assume that the leading coefficient of $s(t)$ has nonzero imaginary part, so that $s_2$ has degree $d$ and $h(t)$ is defined at every $t$ with $s_2(t)\neq0$. We do not specify the exact value of the leading coefficient and we may change it whenever it is more convenient. From Section~\ref{section-Stable Polynomials}  we have that $h \not \equiv 0$ and $h'(t) > 0$ when $s_2(t) \neq 0$.  Throughout this section we write $M\Def\min(d,n-d+1)$. We show in this subsection that $R_0$ and $R_1$ produce a Euclidean chain of length $M$, with all remainders positive on $\R$. It is a complete chain, that is $M=d$, when $n\geq2d-1$. Using Corollary~\ref{2026-11-11-cor1}~(\ref{2026-11-11-cor1-item3}), it is sufficient to show that $(-1)^{j(j-1)/2}\Delta_{j}(t)$ is positive on $\R$, for all $j = 1, \ldots, M$.

\begin{lemma}
    \label{2026-11-29-lem1}
    Let $s(t) = s_1(t) + i s_2(t)$ be the stable polynomial corresponding to $\mathcal{B}$ with a leading coefficient that has nonzero imaginary part. Then, at every $t\in\R$ with $s_2(t)\neq0$, we have
    \begin{equation}
        \label{2026-11-17-eq6}
        \Delta_{j}(t) = (-1)^{j(j-1)/2} K_j \frac{\tau_j(t)}{(h'(t))^j},\,\,\, \mbox{ for $1 \leq j \leq M$,}
        %\qquad\text{where}\quad K_j\Def\prod_{l=1}^{j-1}\big((n-d+1)^2-l^2\big)^{j-l}>0.
    \end{equation}
    where $K_j > 0$ is a constant depending on $n$, $d$ and $j$. Moreover, $(-1)^{j(j-1)/2}\Delta_{j}(t) > 0$ for all $t \in \R$.
\end{lemma}

\begin{proof}
    For $\nu = 1, 2$, define
    \begin{equation*}
      P_\nu(t) \Def \sum_{k=0}^d (-1)^k \binom{n-d+k}{k} s^{(k)}_\nu (t) D^{d-k}.
    \end{equation*}
    That is, $s \Tilde{\mathcal{B}} = P_1 + i P_2$. Using $s = s_1 + i s_2$ and $\Tilde{\mathcal{B}}(t) = R_0(t) + iC(t)R_1(t)$, we have
    \begin{equation*}
\begin{pmatrix}P_1\\P_2\end{pmatrix}
=
\begin{pmatrix}
s_1&-Cs_2\\
s_2&Cs_1
\end{pmatrix}
\begin{pmatrix}R_0\\R_1\end{pmatrix}.
    \end{equation*}
    The determinant of the matrix in this equation is $C(s_1^2 + s_2^2) = C \abs{s}^2$. Since $s$ has no zeros on $\R$ and $C$ is positive on $\R$, the determinant is always positive. Hence we can apply Lemma~\ref{lem:Delta-pair-change} to get that
    \begin{equation}
        \label{2026-11-19-eq2}
\Delta_{j,d}(P_1,P_2)
=
\bigl(C|s|^2\bigr)^j
\Delta_{j}.
    \end{equation}
Our next goal is to calculate $\Delta_{j,d}(P_1,P_2)$ and for that we need the following formula. 

{\it Claim.} We have
\begin{equation*}
    D^{l} \cdot P_\nu = \sum_{k=0}^d (-1)^k \binom{n-d+k-l}{k} s^{(k)}_\nu  D^{d-k+l}, \,\,\, \mbox{ for $l=0,1,\ldots$}.
\end{equation*}

{\it Proof.} The proof is by induction on $l$. When $l = 0$, the right hand side is $P_\nu$ by definition. Assume the formula holds for $l-1\geq0$. Then \eqref{2026-11-12-eq1} gives
\begin{align*}
    D^{l} \cdot P_\nu &= D \cdot (D^{l-1} \cdot P_\nu) \\
    &= \sum_{k=0}^d (-1)^k \binom{n-d+k-l+1}{k} D \cdot (s^{(k)}_\nu  D^{d-k+l-1}) \\
    &=  \sum_{k=0}^d (-1)^k \binom{n-d+k-l+1}{k} (s^{(k)}_\nu D^{d-k+l} + s_\nu^{(k+1)} D^{d-k+l-1}).
\end{align*}
Since $s_\nu^{(d+1)}=0$, we can drop $s_\nu^{(d+1)}D^{l-1}$ from the term corresponding to $k = d$. Separating out 
$s_\nu D^{d+l}$ from the term corresponding to $k = 0$ and rearranging the sum, gives
\begin{align*}
D^{l} \cdot P_\nu
    &= s_\nu D^{d+l} + \sum_{k=1}^{d} \bigg( (-1)^{k-1} \binom{n-d+k-l}{k-1} + (-1)^k \binom{n-d+k-l+1}{k} \bigg)  s_\nu^{(k)} D^{d-k+l} \\
    &= s_\nu D^{d+l} + \sum_{k=1}^{d} (-1)^k \binom{n-d+k-l}{k}  s_\nu^{(k)} D^{d-k+l}. 
\end{align*}
This proves the claim. \hfill \qed

Therefore, we have
\begin{equation*}
    D^{j-l} \cdot P_\nu = \sum_{k=0}^d (-1)^k \binom{n-d+k-j+l}{k} s^{(k)}_\nu  D^{d-k+j-l}, \,\, \mbox{ for $1 \leq l \leq j$}.
\end{equation*}
The $k$-th entry of vector $E_{j,d}(D^{j-l} \cdot P_\nu)$ is $\operatorname{coeff}_{d-k+j} (D^{j-l} \cdot P_\nu)$, for $1 \leq k \leq 2j$. When $k < l$, it is zero since $D^{j-l} \cdot P_\nu$ has degree $d+j-l$. When $k \geq l$, we have
\begin{align*}
    \operatorname{coeff}_{d-k+j} (D^{j-l} \cdot P_\nu) = (-1)^{k-l} \binom{n-d+k-j}{k-l} s^{(k-l)}_{\nu} = (-1)^{k-l} \frac{(n-d+k-j)!}{(n-d+l-j)!} \frac{s^{(k-l)}_{\nu}}{(k-l)!} .
\end{align*}
Note that in the binomial coefficient we have $n-d+k-j\geq0$, that is, $j\leq (n-d+1)+k-1$, since $k\geq1$ and $j\leq M$. 
%Apart from the standing assumption $n\geq d$, this is the only place in the construction of the chain where a lower bound on $n$ is used; for $j=d$ it requires $n\geq2d-1$.

Since the columns of the matrix defining $\Delta_{j,d} (P_1, P_2)$ are given by $E_{j,d}(D^{j-l} \cdot P_\nu)$, for $1 \leq l \leq j$, it follows that for $1 \leq k \leq 2j$ every entry of row $k$ of the matrix has a common factor $(-1)^k(n-d+k-j)!$ and every entry of column $l$ and $j + l$ has a common factor $(-1)^{-l}/(n-d+l-j)!$. Moving these factors out gives
\begin{equation}
    \label{2026-11-19-eq1}
    \Delta_{j,d} (P_1, P_2) = \frac{\prod_{k=1}^{2j} (-1)^k(n-d+k-j)!}{\prod_{l=1}^{j} ((n-d+l-j)!)^2} \det (
        S_1 \,\, S_2),
\end{equation}
where $S_\nu$  is a $2j \times j$ matrix, defined by
\begin{equation*}
    (S_\nu)_{k,l} := 
    \left\{
    \begin{array}{ll}
    \displaystyle
        \frac{s^{(k-l)}_{\nu}}{(k-l)!} & k \geq l, \\[2mm]
        0 & k < l,
    \end{array}
    \right.
    \,\, \mbox{ for $\nu = 1,2$.}
\end{equation*}

It remains to calculate $\det (S_1 \,\, S_2)$. For that we factor the matrix $(S_1 \,\, S_2)$ into a product of two matrices.
Define a $2j \times 2j$ matrix $L$, by
\begin{equation*}
L_{k,m} :=
\left\{
    \begin{array}{ll}
\displaystyle
\frac{s_2^{(k-m)}}{(k-m)!} & k\geq m,\\[2mm]
0 & k < m.
\end{array}
\right.
\end{equation*}
Since $L$ is a lower triangular matrix, with diagonal entries all equal to $s_2$, we have $\det L = s_2^{2j}$.

Also define a $2j \times j$ matrix $N$, by
 \begin{equation*}
N_{k,l} :=
\left\{
    \begin{array}{ll}
\displaystyle
\frac{h^{(k-l)}}{(k-l)!} & k\geq l,\\[2mm]
0 & k < l,
\end{array}
\right.
\end{equation*}
and split it into two $j \times j$ matrices $N_1$ and $N_2$, such that
\begin{equation*}
    N =: \begin{pmatrix}
        N_1 \\
        N_2
    \end{pmatrix}.
\end{equation*}
We have
\begin{equation*}
    (N_2)_{k,l} = \frac{h^{(j+k-l)}}{(j+k-l)!} = (H_j)_{k,j-l+1}, \,\, \mbox{ for $k,l=1,\ldots, j$}.
\end{equation*}
So $N_2$ is $H_j$ with the columns reversed, giving
\begin{equation*}
    \det N_2 = (-1)^{j(j-1)/2} \tau_j.
\end{equation*}

{\it Claim.} We have the factoriazation
\begin{equation*}
    (S_1 \,\, S_2) = L \begin{pmatrix}
        N_1 & I_j \\
        N_2 & 0
    \end{pmatrix}.
\end{equation*}

{\it Proof.}
Indeed, for $1 \le k \le 2j$ and $1 \le l \le j$, we have
\begin{align*}
(L N)_{k,l} &= \sum_{m=1}^{2j} L_{k,m} N_{m,l} =\sum_{m=l}^{k}
\frac{s_2^{(k-m)}}{(k-m)!}
\frac{h^{(m-l)}}{(m-l)!} =
\frac{1}{(k-l)!}
\sum_{m=l}^{k}
\binom{k-l}{m-l}
s_2^{(k-m)}h^{(m-l)}\\
&=
\frac{1}{(k-l)!}(s_2h)^{(k-l)} =
\frac{s_1^{(k-l)}}{(k-l)!} = (S_1)_{k,l}
\end{align*}
and
\begin{align*}
    \big(L (I_j \,\, 0)^T \big)_{k,l} = L_{k,l} = (S_{2})_{k,l}.
\end{align*}
This proves the identity. \hfill \qed

Thus we calculate $\det (S_1 \,\,S_2)$ to be
\begin{align*}
    \det (S_1 \,\, S_2) &= \det L \det \begin{pmatrix}
        N_1 & I_j \\
        N_2 & 0
    \end{pmatrix} = s_2^{2j} (-1)^j \det \begin{pmatrix}
     I_j &   N_1   \\
      0&  N_2
    \end{pmatrix} = s_2^{2j} (-1)^j \det N_2 \\
    &= s_2^{2j} (-1)^j (-1)^{j(j-1)/2} \tau_j.
\end{align*}

Substituting into \eqref{2026-11-19-eq1} and noting that $\prod_{k=1}^{2j} (-1)^k = (-1)^j$, we have
\begin{align*}
    \Delta_{j,d} (P_1, P_2) &= \frac{\prod_{k=1}^{2j} (-1)^k(n-d+k-j)!}{\prod_{l=1}^{j} ((n-d+l-j)!)^2} s_2^{2j} (-1)^j (-1)^{j(j-1)/2} \tau_j \\
    &= (-1)^{j(j-1)/2} \frac{\prod_{k=1}^{2j} (n-d+k-j)!}{\prod_{l=1}^{j} ((n-d+l-j)!)^2} s_2^{2j}  \tau_j.
\end{align*}
Finally, substituting this back into \eqref{2026-11-19-eq2}, we get
\begin{equation*}
\Delta_{j} =  (-1)^{j(j-1)/2} \frac{\prod_{k=1}^{2j} (n-d+k-j)!}{\prod_{l=1}^{j} ((n-d+l-j)!)^2} \left( \frac{s_2^2}{C|s|^2} \right)^j  \tau_j.
\end{equation*}
Since $C = -(n-d+1) \operatorname{Im}(s'/s)$, we have
\begin{equation*}
    C = -(n-d+1) \operatorname{Im} \frac{s_1' + i s_2'}{s_1 + is_2} = -(n-d+1) \frac{s_2' s_1 - s_1' s_2}{s_1^2 + s_2^2} = (n-d+1) \frac{s_1' s_2 - s_2' s_1}{\abs{s}^2}.
\end{equation*}
Using $h' = (s_1's_2 - s_2's_1)/s_2^2$, we get
\begin{equation*}
    \frac{s_2^2}{C\abs{s}^2} = \frac{1}{(n-d+1)h'}.
\end{equation*}

Hence \eqref{2026-11-17-eq6} holds with
\begin{equation*}
   K_j := \frac{1}{(n-d+1)^j} \frac{\prod_{k=1}^{2j} (n-d+k-j)!}{\prod_{l=1}^{j} ((n-d+l-j)!)^2} > 0.
\end{equation*}

%and it remains to show that this number equals $K_j$. Put $m\Def N-j\geq0$, so that $n-d+k-j=m+k-1$. Splitting the product in the numerator into the factors with $k\leq j$ and those with $k>j$, the number becomes
%\begin{equation*}
%N^{-j}\prod_{l=1}^{j}\frac{(m+l+j-1)!}{(m+l-1)!}=N^{-j}\prod_{l=1}^{j}\prod_{p=0}^{j-1}\big(N+(l+p-j)\big).
%\end{equation*}
%For an integer $a$ with $\abs a\leq j-1$, the number of pairs $(l,p)$ with $1\leq l\leq j$, $0\leq p\leq j-1$ and $l+p-j=a$ is $j-\abs a$, and there are no such pairs if $\abs a\geq j$. Hence the double product equals $N^j\prod_{i=1}^{j-1}\big((N+i)(N-i)\big)^{j-i}$, and the number is $K_j$. Since $j\leq N$, every factor $N^2-i^2$ with $1\leq i\leq j-1$ is positive, so $K_j>0$. We have therefore proved \eqref{2026-11-17-eq6}.\revnote{New: the evaluation of the constant in product form. This also explains Remark~\ref{2026-11-26-rem-final}(iii): the factorial expression is not defined for $j>N$, whereas the product $K_j$ vanishes for $N<j\leq d$.}

We now show that $(-1)^{j(j-1)/2}\Delta_{j}(t) > 0$ for all $t \in \R$. If $s_2(t)\neq0$, then $h'(t) > 0$ by Section~\ref{section-Stable Polynomials}, and $\tau_j(t) > 0$ by Lemma~\ref{2026-11-19-lem1}, so $(-1)^{j(j-1)/2}\Delta_{j}(t) > 0$ by \eqref{2026-11-17-eq6}. If $s_2(t)=0$, then $s_1(t) \neq 0$, since $s$ is stable and $t$ is real. Choose a small $\varepsilon > 0$, such that $\varepsilon s_1 + s_2$ still has degree $d$. Then the stable polynomial
\begin{equation*}
    (1 + i\varepsilon)s = (1+i\varepsilon)(s_1 + i s_2) = s_1 - \varepsilon s_2 + i( \varepsilon s_1 + s_2 )
\end{equation*}
has an imaginary part of degree $d$ which does not vanish at $t$. Multiplying $s$ by the constant $1+i\varepsilon$ does not change $R_0$, $R_1$ and $C$, as noted at the beginning of this subsection, so it does not change $\Delta_j$. Applying the first case to $(1 + i\varepsilon)s$, we obtain $(-1)^{j(j-1)/2}\Delta_{j}(t) > 0$.
\end{proof}

We arrive at the main result of this subsection.
\begin{theorem}
    \label{cor:affinechain}
    The operators $R_0$ and $R_1$, defined in \eqref{2026-11-19-eq3}, produce a Euclidean chain $R_0, R_1, \ldots, R_M$ in $\mathcal P[D]$ of length $M$. Its remainders $r_1, \ldots, r_{M-1}$ are positive everywhere on $\R$ and 
    \begin{equation}
    \label{2026-11-26-eq4}
        r_j = \Tilde{K_j} \frac{\tau_{j-1} \tau_{j+1}}{\tau_j^2}, \,\, \mbox{ for $1\leq j\leq M-1$.}
        %\qquad\text{where}\quad\Tilde K_j\Def N^2-j^2>0,
    \end{equation}
    where $\Tilde{K_j} > 0$ is a constant depending on $n$, $d$ and $j$. In particular, if $n\geq2d-1$, then $R_0$ and $R_1$ produce a complete chain $R_0,\ldots,R_d$ with $R_d=1$.
\end{theorem}

\begin{proof}
    The previous lemma shows that $R_0$ and $R_1$ satisfy the assumptions of Corollary~\ref{2026-11-11-cor1}~(\ref{2026-11-11-cor1-item3}). Therefore they produce a chain of length $M$ with all remainders positive everywhere. Put $K_0\Def1$; then \eqref{2026-11-17-eq6} also holds for $j=0$, since $\Delta_0=\tau_0=1$. By Corollary~\ref{2026-11-11-cor1}~(\ref{2026-11-11-cor1-item2}) and \eqref{2026-11-17-eq6} applied with indices $j-1$, $j$, and $j+1\leq M$, we have
    \begin{align*}
        r_j &= - ( \Delta_{j-1} \Delta_{j+1} )/\Delta_{j}^2 \\
        &= (-1)^{1+ (j-1)(j-2)/2 + (j+1)j/2} \frac{K_{j-1}K_{j+1}}{K_j^2} \frac{(h')^{2j}}{(h')^{j-1}(h')^{j+1}} \frac{\tau_{j-1} \tau_{j+1}}{\tau_j^2} \\
        &= \frac{K_{j-1}K_{j+1}}{K_j^2} \frac{\tau_{j-1} \tau_{j+1}}{\tau_j^2},
    \end{align*}
    where we used
    \begin{equation*}
        1+ (j-1)(j-2)/2 + (j+1)j/2 = j(j-1) +2.
    \end{equation*}
    Setting $\Tilde{K_j} \Def K_{j-1}K_{j+1}/K_j^2$ proves the lemma.
\end{proof}

\subsection{Euclidean Chain from $R_0^\theta$ and $R_1^\theta$}
\label{subsection-thetachain}
We now transform the Euclidean chain $R_0,\ldots,R_M$ obtained from $R_0$ and $R_1$ into a chain beginning with $R_0^\theta$ and $R_1^\theta$.

Recall from Section~\ref{section-the operator B and its action on U} the substitution $t=\tan\theta$ and $D=(\cos\theta)^2\,D_\theta$, on each interval where $\cos\theta\neq0$. For a monic operator $R\in\mathcal P[D]$ of degree $e$ we define, on each such interval, the operator $R^*$ by
\begin{equation}
\label{eq:conj}
R^*(\theta) g(\theta)\Def (\cos\theta)^{n-2e} R (\tan\theta)\big[(\cos\theta)^{-n}g(\theta)\big].
\end{equation}
By \eqref{2026-12-04R0theta} and \eqref{2026-12-04R1theta},  we have
\begin{align}
\label{2026-12-05-R}
R_0^*(\theta) =R_0^\theta(\theta)\,\, \mbox{ and } \,\, R^*_1(\theta) =R_1^\theta(\theta)
\end{align}
and since the right-hand sides are defined for all $\theta$, so are the left-hand sides. As in Section~\ref{section-the operator B and its action on U}, since $R$ is monic of degree $e$ in $D$, we have
\begin{align*}
    R^*(\theta) g(\theta) &= (\cos\theta)^{n-2e} R (\tan\theta)\big[(\cos\theta)^{-n}g(\theta)\big] \\
    &= (\cos\theta)^{n-2e} D^e\big[(\cos\theta)^{-n}g(\theta)\big] +\text{terms with lower derivatives of $g(\theta) $} \\
     &= (\cos\theta)^{n} D^e_\theta \big[(\cos\theta)^{-n}g(\theta)\big] +\text{terms with lower derivatives of $g(\theta) $} \\
    &=g^{(e)}(\theta) +\text{terms with lower derivatives of $g(\theta) $}.
\end{align*}
Hence $R^*$ is monic of degree $e$ in $D_\theta$. Its coefficients are real analytic on each interval where $\cos\theta\neq0$ and they are real-valued if those of $R$ are real-valued.

\begin{lemma}
\label{lem:conj-transfer}
Let $R_{j-1}$, $R_j$, $R_{j+1}$, $\alpha_j$ and $r_j$ be as in the chain of Theorem~\ref{cor:affinechain}. Then, on every interval where $\cos\theta\neq0$, we have
\begin{equation}
\label{2026-12-05-eq4}
R_{j-1}^*=(D_\theta+\alpha_j^*)\cdot R_j^*-r_j^*\, R_{j+1}^*,\,\, \mbox{ for $1\leq j\leq M-1$,}
\end{equation}
where
\begin{equation*}
%\label{2026-11-26-eq3}
\alpha_j^*(\theta)\Def\big(n-2(d-j)\big)\tan\theta+(\cos \theta)^{-2}\,\alpha_j(\tan\theta)\,\,\, \text{ and } \,\,\, r_j^*(\theta)\Def(\cos \theta)^{-4}\,r_j(\tan\theta)>0.
\end{equation*}
\end{lemma}

\begin{proof}
Substituting $t$ by $\tan \theta$ and $D$ by $(\cos\theta)^2 D_\theta$ into \eqref{2026-12-05-eq1}, we have
\begin{equation}
    \label{2026-12-05-eq2}
    R_{j-1}(\tan \theta)=((\cos \theta)^2D_\theta+\alpha_j(\tan \theta))\cdot R_j(\tan \theta)-r_j(\tan \theta)R_{j+1}(\tan \theta).
\end{equation}
By \eqref{eq:conj}, we obtain
\begin{align*}
    R_{j-1}(\tan \theta)[(\cos\theta)^{-n}g(\theta)]&=(\cos\theta)^{2(d-(j-1))-n}R_{j-1}^*(\theta) g(\theta), \\
    R_j(\tan \theta)[(\cos\theta)^{-n}g(\theta)]&=(\cos\theta)^{2(d-j)-n}R_j^*(\theta) g(\theta), \text{ and } \\
    R_{j+1}(\tan \theta)[(\cos\theta)^{-n}g(\theta)]&=(\cos\theta)^{2(d-(j+1))-n}R_{j+1}^*(\theta) g(\theta).
\end{align*}
Substituting the right hand side of these three formulas into \eqref{2026-12-05-eq2}, applied to the function $(\cos\theta)^{-n}g(\theta)$, and dividing both sides of the formula by $(\cos\theta)^{2(d-(j-1))-n}$ gives
\begin{align*}
R_{j-1}^*(\theta) g(\theta)
&= (\cos\theta)^{n-2(d-(j-1))} \big((\cos\theta)^2D_\theta+\alpha_j(\tan\theta)\big)\big[(\cos\theta)^{2(d-j)-n}R_j^*(\theta) g(\theta)\big] \\
&\hspace{0.5cm}-r_j(\tan \theta) (\cos \theta)^{-4} R_{j+1}^*(\theta) g(\theta) \\
&= (\cos\theta)^{n-2(d-j)} (2(d-j)-n) (\cos \theta)^{2(d-j)-n-1} (- \sin \theta)    R_j^*(\theta) g(\theta) \\
&\hspace{0.5cm}+ D_\theta [R_j^*(\theta)g(\theta)] + (\cos \theta)^{-2} \alpha_j(\tan \theta) R_j^*(\theta) g(\theta)- r_j(\tan \theta) (\cos \theta)^{-4} R_{j+1}^*(\theta) g(\theta) \\
&= \big(D_\theta + (n-2(d-j))\tan\theta+(\cos \theta)^{-2}\,\alpha_j(\tan\theta) \big) [R_j^*(\theta)g(\theta)] \\
 &\hspace{0.5cm} -r_j(\tan \theta)(\cos \theta)^{-4} R_{j+1}^*(\theta) g(\theta).
\end{align*}
Substituting $\alpha_j^{*}$ and $r_j^*$ into the above formula proves \eqref{2026-12-05-eq4}.
Finally, $r_j>0$ by Theorem~\ref{cor:affinechain}, so $r^*>0$.
\end{proof}

Fix a stable polynomial $s$ as in Subsection~\ref{subsection-affinechain}, so that $s_2$ has degree $d$, and let $\rho_1,\ldots,\rho_d$ be the zeros of $s_2$. Let $c_I>0$, for $I\subseteq\{1,\ldots,d\}$,  be the constants in Lemma~\ref{2026-11-19-lem1}. Define
\begin{equation*}
    \Phi_j(\theta) \Def
\sum_{\substack{I\subseteq\{1,\ldots,d\}\\ |I|=j}}
c_I
\prod_{k\notin I}
\big(\rho_k\cos\theta-\sin\theta\big)^{2j}, \,\, \mbox{ for $0\leq j\leq d$,}
\end{equation*}
with $c_\emptyset\Def1$, so that $\Phi_0\equiv1$. Each $\Phi_j$ is a trigonometric polynomial.

\begin{lemma}
\label{lem:Phi}
The following properties hold.
\begin{enumerate}[label=(\roman*), ref=\roman*]
\item \label{lem:Phi-item1} $\Phi_j(\theta)>0$ for all $\theta\in\R$ and $0\leq j\leq d$.
\item \label{lem:Phi-item2} For every $\theta$, we have
\begin{equation*}
r_j^*(\theta) = \Tilde{K}_j\,\frac{\Phi_{j-1}(\theta)\,\Phi_{j+1}(\theta)}{\Phi_j^2(\theta)}, \,\, \mbox{ for $1\leq j\leq M-1$},
\end{equation*}
Where $\Tilde{K}_j>0$ is the constant from \eqref{2026-11-26-eq4}.
This shows that $r_j^*(\theta)>0$ is well-defined on all of $\R$.
\end{enumerate}
\end{lemma}

\begin{proof}
(\ref{lem:Phi-item1}) For $j=0$ this is clear. Let $1\leq j\leq d$ and $\theta\in\R$. If $\cos\theta=0$, then $\rho_k\cos\theta-\sin\theta=-\sin\theta=\pm1$ for every $k$, and $\Phi_j(\theta)=\sum_Ic_I>0$. If $\cos\theta\neq0$, then $\rho_k\cos\theta-\sin\theta=0$ means $\rho_k=\tan\theta$, which happens for at most one $k$, since the $\rho_k$ are distinct, by Lemma~\ref{2026-11-16-lem1}. If it happens for no $k$, every term of $\Phi_j(\theta)$ is positive. If it happens for some $k$, the terms with $k\in I$ are positive, there is at least one such $I$ since $j\geq1$, and the other terms vanish. In all cases $\Phi_j(\theta)>0$.

(\ref{lem:Phi-item2}) First let $\theta$ be such that $\cos\theta\neq0$ and $\tan\theta\neq\rho_k$ for all $k$, so that $s_2(\tan\theta)\neq0$. Since $\rho_k-\tan\theta=(\rho_k\cos\theta-\sin\theta)/\cos\theta$, Lemma~\ref{2026-11-19-lem1} gives
\begin{equation*}
\tau_j(\tan\theta)=\sum_{\substack{I\subseteq\{1,\ldots,d\}\\ |I|=j}}\frac{c_I(\cos\theta)^{2j^2}}{\prod_{k\in I}(\rho_k\cos\theta-\sin\theta)^{2j}}=\frac{\Phi_j(\theta)(\cos\theta)^{2j^2}}{\big(\prod_{k=1}^d(\rho_k\cos\theta-\sin\theta)\big)^{2j}}, \,\, \mbox{ for $0\leq j\leq d$.}
\end{equation*}
(For $j=0$ both sides are equal to $1$). Hence, by \eqref{2026-11-26-eq4}, we have
\begin{align*}
r_j^*(\theta) = (\cos \theta)^{-4}\,r_j(\tan\theta)&=(\cos \theta)^{-4} \,\Tilde{K}_j\,\frac{\tau_{j-1}(\tan\theta)\,\tau_{j+1}(\tan\theta)}{\tau_j^2(\tan\theta)}\\
&=\Tilde{K}_j\,\frac{\Phi_{j-1}(\theta)\,\Phi_{j+1}(\theta)}{\Phi_j^2(\theta)}\,(\cos\theta)^{2(j-1)^2+2(j+1)^2-4j^2-4}\\
&\hspace{0.5cm}\times\bigg(\prod_{k=1}^d(\rho_k\cos\theta-\sin\theta)\bigg)^{4j-2(j-1)-2(j+1)}\\
&=\Tilde{K}_j\,\frac{\Phi_{j-1}(\theta)\,\Phi_{j+1}(\theta)}{\Phi_j^2(\theta)},
\end{align*}
since $2(j-1)^2+2(j+1)^2-4j^2=4$ and $4j-2(j-1)-2(j+1)=0$.
\end{proof}

\begin{theorem}
    \label{2026-11-26-cor-thetachain}
    Let $R_0^\theta,R_1^\theta\in\mathcal C[D_\theta]$ and $C^\theta\in\mathcal C$ be as in \eqref{2026-11-26-eq8}. Then $R_0^\theta$ and $R_1^\theta$ produce a Euclidean chain $R_0^\theta, R_1^\theta, \ldots, R_M^\theta \in \mathcal{C}[D_\theta]$ of length $M$, with $\alpha^\theta_1,\ldots,\alpha^\theta_{M-1}\in\mathcal C$ and $r^\theta_1,\ldots,r^\theta_{M-1}\in\mathcal C$, such that
    \begin{equation*}
        R^\theta_{j-1} = (D_\theta + \alpha_j^\theta) \cdot R_j^\theta - r_j^\theta R_{j+1}^\theta,\,\, \mbox{ for $j = 1, \ldots, M-1$}
    \end{equation*}
    and $r^\theta_j>0$ on $\R$. If $n\geq2d-1$,  the chain is complete and $R^\theta_d=1$.
\end{theorem}

\begin{proof}
We run the Euclidean algorithm of Subsection~\ref{subsection-euclid} in $\mathcal C[D_\theta]$, starting from $R^\theta_0,R^\theta_1\in\mathcal C[D_\theta]$. By \eqref{2026-12-05-R}, we have that $R^\theta_0 =R_0^*$ and $R^\theta_1 =R_1^*$ are defined everywhere on $\R$. Suppose that for some  $1\leq j\leq M-1$ the operators $R^\theta_0,\ldots,R^\theta_j\in\mathcal C[D_\theta]$ have been constructed, with $R^\theta_k =R_k^*$ defined everywhere on $\R$, for $0\leq k\leq j$. The division step gives unique $\alpha^\theta_j\in\mathcal C$ and $X^\theta_j\in\mathcal C[D_\theta]$ of degree at most $d-j-1$ with
\begin{equation*}
R^\theta_{j-1}=(D_\theta+\alpha^\theta_j)\cdot R^\theta_j-X^\theta_j .
\end{equation*}
On an interval where $\cos\theta\neq0$, Lemma~\ref{lem:conj-transfer} gives another such decomposition
\begin{align}
\label{2026-12-05-Decomp}
R_{j-1}^\theta=(D_\theta+\alpha_j^*)\cdot R_j^\theta-r_j^*\, R_{j+1}^*,
\end{align}
where we used the assumption that $R_{j-1}^\theta = R_{j-1}^*$ and $R_{j}^\theta = R_{j}^*$.

Decomposition \eqref{2026-12-05-Decomp} is unique on any interval where $\cos\theta\neq0$. Indeed, if $(D_\theta+\alpha)\cdot R-X=(D_\theta+\hat\alpha)\cdot R-\hat X$, where $R$ is monic of degree $e$ and $X$, $\hat X$ have degree at most $e-1$, then $(\alpha-\hat\alpha)R=X-\hat X$, and comparing the coefficients of $D_\theta^e$ gives $\alpha=\hat\alpha$, and then $X=\hat X$. 

Hence, wherever $\cos\theta\neq0$, we have $\alpha^\theta_j = \alpha^*_j$, $X^\theta_j=r_j^* \,R_{j+1}^*$. This shows that 
$\alpha^*_j$ and $r_j^* \,R_{j+1}^*$ can be extended periodically on all of $\R$. By Lemma~\ref{lem:Phi}(\ref{lem:Phi-item2}), $r_j^* >0$ is defined on all of $\R$, hence $R_{j+1}^*$ is. Thus we just define $r_j^\theta := r_j^*$ and $R^\theta_{j+1}\Def R^*_{j+1}$. This completes the induction.
\end{proof}

%************************************************************************************************************************
\section{Proof of Theorems~\ref{2026-12-09-thm1} and \ref{MAIN THEOREM}}
\label{section-Proof of the Main Theorem}
%************************************************************************************************************************
Throughout this section, $U$ is a real homogeneous polynomial over $\R^2$ of degree $n$, such that $\mathcal{B}U$ has no zero on $\R^2 \setminus \{ 0 \}$, and $g(\theta)=U(\cos\theta,\sin\theta)$ as in \eqref{2026-11-02-eq2}. When  $n \ge 2d -1$, let $R^\theta_0,R^\theta_1,\ldots,R^\theta_d$ be the complete Euclidean chain of Theorem~\ref{2026-11-26-cor-thetachain}, with the functions $\alpha^\theta_j$ and $r^\theta_j>0$. Since $R^\theta_{d-1}$ is monic of degree $1$, we can write
\begin{equation*}
    R^\theta_{d-1}=: D_\theta+\alpha^\theta_d
\end{equation*}
for a function $\alpha^\theta_d$. The functions $C^\theta$, $\alpha^\theta_j$, $r^\theta_j$ and the coefficients of the operators $R^\theta_j$ are in $\mathcal{C}$, that is real-valued, real analytic and $2\pi$-periodic functions on $\R$. Recall from Section~\ref{section-the operator B and its action on U} that
\begin{equation}
    \label{2026-11-26-eq-start}
    \operatorname{ind} (\mathcal{B}U) = \operatorname{wind}(\mathcal BU)= -d + \operatorname{wind}(\Tilde{\mathcal{B}}^\theta g) =-d+\operatorname{wind}\big(R^\theta_0g+iC^\theta R^\theta_1g\big).
\end{equation}

\subsection{\texorpdfstring{The zeros of $g$}{The zeros of g}}

\begin{lemma}
    The following properties hold for $g$.
    \label{2026-11-26-lem-zerosofg}
    \begin{enumerate}[label=(\roman*), ref=\roman*]
        \item \label{2026-11-26-lem-zerosofg-item1} The function $g$ is not identically zero, and 
        $$
        \displaystyle\sum_{a\in[0,2\pi)}\ord_ag=2b(U).
        $$
        \item \label{2026-11-26-lem-zerosofg-item2} Every zero of $g$ has order at most $d$.
    \end{enumerate}
\end{lemma}

\begin{proof}
    (\ref{2026-11-26-lem-zerosofg-item1}) Since $\mathcal BU\not\equiv0$, we have $U\not\equiv0$ and in particular $g \not \equiv 0$. Over $\C$, the homogeneous polynomial $U$ is a product of linear factors: if $f(t)=U(1,t)=c\prod_\alpha(t-t_\alpha)$ has degree $e\leq n$, then $U(x,y)=x^nf(y/x)=c\,x^{n-e}\prod_\alpha(y-t_\alpha x)$. Since $U$ is real, the non-real factors come in complex conjugate pairs. Hence
    \begin{equation*}
        U=cl_1^{m_1}\cdots l_k^{m_k}\Tilde{U},
    \end{equation*}
    where $l_k$ are pairwise non-proportional real linear forms, so that $m_1+\cdots+m_k=b(U)$, and $\Tilde{U}$ is a product of factors $(x+t_ky)(x+\overline{t}_ky)=\abs{x+t_ky}^2$ with $t_k\not\in\R$. Such a factor does not vanish at nonzero points in $\R^2$, so $\Tilde{U}(\cos\theta,\sin\theta)\neq0$ for all $\theta$. Therefore the zeros of $g$ are from the real linear forms. A real linear form $l_\alpha(x,y)=x+t_\alpha y$, $t_\alpha \in \R$,  in polar coordinates with $r = 1$, becomes $l_\alpha(\cos\theta,\sin\theta)=\sqrt{1^2+t_\alpha^2}\cos(\theta-\theta_\alpha)$, for some $\theta_\alpha \in \R$, so it has exactly two zeros in $[0,2\pi)$, namely, $\theta_\alpha+\frac\pi2$ and $\theta_\alpha+\frac{3\pi}2$ modulo $2\pi$, and both are simple. Non-proportional forms have different zeros. Hence the zeros of $g$ in $[0,2\pi)$ are the $2k$ zeros of $l_1,\ldots,l_k$ and at the two zeros of $l_\alpha$ the function $g$ has order $m_\alpha$. This proves (\ref{2026-11-26-lem-zerosofg-item1}).

    (\ref{2026-11-26-lem-zerosofg-item2}) Suppose that $g$ has a zero $a$ of order $m>d$. The operators $R^\theta_0$ and $R^\theta_1$ have degrees $d$ and $d-1$, so $R^\theta_0g$ and $R^\theta_1g$ are $\mathcal{C}$-linear combinations of $g,g',\ldots,g^{(d)}$, and therefore vanish at $a$. By \eqref{2026-11-06-eq2} with $r=1$ and \eqref{2026-11-26-eq8},
    \begin{equation*}
        \mathcal BU(\cos a,\sin a)=a_d(a) \Tilde{\mathcal{B}}^\theta(a) g(a)=a_d(a)\big(R^\theta_0g(a)+iC^\theta(a)R^\theta_1g(a)\big)=0,
    \end{equation*}
    which contradicts our assumption that $\mathcal{B}U$ has no zeros on the unit circle.
\end{proof}

In particular, every real linear factor of $U$ has multiplicity at most $d$, whenever $\mathcal{B}U$ has no zero on $\R^2 \setminus \{ 0 \}$.

\subsection{A perturbation}
We shall apply the comparison lemma (Lemma~\ref{2026-11-26-lem-comparison}) to the functions $R^\theta_jg$. That lemma needs that these functions are not identically zero and this can fail.

\begin{example}
    \label{2026-11-26-ex-degenerate}
    Let $d=2$, $\beta_1=0$ and $\beta_2=-\frac13$, so that $\mathcal B=\partial_z(\partial_z-\frac13\partial_{\overline z})$ and $s(t)=\frac16(t+i)(t+2i)$. Let $n\geq4$ be even and $U(x,y)=(2x^2+y^2)^{n/2}$. Computation gives
    \begin{equation*}
        \mathcal BU(x,y) = \frac{n(n-2)}{3}(x-iy)(2x-iy)(2x^2+y^2)^{(n-4)/2}.
    \end{equation*}
    On the unit circle,
    \begin{equation*}
\mathcal BU(\cos\theta,\sin\theta) = \frac{n(n-2)}{3}e^{-i\theta}(2\cos\theta-i\sin\theta)(1+\cos^2\theta)^{(n-4)/2}.
\end{equation*}
    Note that each multiple never vanishes, hence $\mathcal BU$ is nonzero on the unit circle. We also note that $b(U)=0$ and $\operatorname{wind} (\mathcal BU) = -2$, since each of $e^{-i\theta}$ and $(2\cos\theta-i\sin\theta)$ contribute winding number $-1$. 
    
    In this example, $R_1^\theta g \equiv 0$: computation gives $\operatorname{Im}(s(t)'/s(t))=-\frac{3t^2+6}{(t^2+1)(t^2+4)}$ and $\operatorname{Im}(s''(t)/s(t))=-\frac{6t}{(t^2+1)(t^2+4)}$, using \eqref{2026-11-06-eq1} and \eqref{2026-11-19-eq3}, 
    \begin{equation*}
        R_1(t)=D-\frac n2\,\frac{\operatorname{Im}(s''(t)/s(t))}{\operatorname{Im}(s(t)'/s(t))}=D-\frac{nt}{t^2+2}.
    \end{equation*}
    The function $f(t)=U(1,t)=(t^2+2)^{n/2}$ satisfies $f'(t)=\frac{nt}{t^2+2}f$, so $R_1f\equiv0$, and therefore $R^\theta_1g\equiv0$ by \eqref{2026-12-04R1theta}.
\end{example}

We can avoid this problem by perturbing $g$ slightly using a real trigonometric polynomial, which is an analytic $2\pi$-periodic function. 
\begin{lemma}
    \label{2026-11-26-lem-perturbation}
    Let $R_0^\theta,R_1^\theta\in\mathcal C[D_\theta]$ and $C^\theta\in\mathcal C$ be as in \eqref{2026-11-26-eq8}. Let $R_0^\theta$ and $R_1^\theta$ produce the Euclidean chain $R_0^\theta, R_1^\theta, \ldots, R_M^\theta \in \mathcal{C}[D_\theta]$ of length $M$ as in Theorem~\ref{2026-11-26-cor-thetachain}.  There is a real trigonometric polynomial $P$ with the following properties. For all real $\eta\neq0$, sufficiently close to zero, the function $g_\eta\Def g+\eta P$ satisfies:
    \begin{enumerate}[label=(\roman*), ref=\roman*]
        \item \label{2026-11-26-lem-perturbation-item1} $g_\eta$ has the same zeros in $[0,2\pi)$ as $g$, with the same orders;
        \item \label{2026-11-26-lem-perturbation-item2} $R^\theta_jg_\eta\not\equiv0$ for $0\leq j\leq M$;
        \item \label{2026-11-26-lem-perturbation-item3} $R^\theta_0g_\eta+iC^\theta R^\theta_1g_\eta$ has no zeros, and $\operatorname{wind}(R^\theta_0g_\eta+iC^\theta R^\theta_1g_\eta)=\operatorname{wind}(R^\theta_0g+iC^\theta R^\theta_1g)$.
    \end{enumerate}
\end{lemma}

\begin{proof}
    Let $Z\subset[0,2\pi)$ be the set of zeros of $g$, it is finite by Lemma~\ref{2026-11-26-lem-zerosofg}. Fix $\theta_*\in[0,2\pi)\setminus Z$ and an integer $N_0>d$. For each $j$, the operator 
$$
R^\theta_j =: p_{j,d}(t)   D^{d}_\theta + p_{j,d-1}(t) D^{d-1}_\theta + \cdots + p_{j,1}(t) D_\theta + p_{j,0}(t)
$$ 
is monic of degree $d-j$, that is $p_{j,d-j} \equiv 1$ and $p_{j,k} \equiv 0$ for all  $k > d-j$. So for any $2\pi$-periodic real analytic function $\phi$, we have
$$ 
(R^\theta_j\phi)(\theta_*) = p_{j,d}(\theta_*)   \phi^{(d)}(\theta_*) + p_{j,d-1}(\theta_*) \phi^{(d-1)}(\theta_*) + \cdots + p_{j,1}(\theta_*) \phi'(\theta_*) + p_{j,0}(\theta_*)\phi (\theta_*).
$$ 
Consider this as a linear functional of the vector $(\phi(\theta_*),\phi'(\theta_*),\ldots,\phi^{(d)}(\theta_*))\in\R^{d+1}$ in which the coefficient of $\phi^{(d-j)}(\theta_*)$ is $1$. For each $0 \le j \le M$,
 the vectors for which $\{v \in \R^{d+1} : \sum_{l=0}^{d} p_{j,l}(\theta_*) v_l =0\}$  (that is, the kernel of the $j$-th linear functional) form a hyperplane in $\R^{d+1}$. Choose a vector $\mathbf c = (\mathbf{c}_0, \mathbf{c}_1,\ldots, \mathbf{c}_d )\in\R^{d+1}$ outside of the union of these hyperplanes.

{\it Claim.} There is a real trigonometric polynomial $P$, such that
    \begin{align}
    \label{2026-11-29-eq1} 
        (P(\theta_*),\ldots,P^{(d)}(\theta_*))=\mathbf c \,\,\, \text{ and } \,\,\,  
        \text{$P$ has order at least $2N_0$ at every point of $Z$.} 
    \end{align}
    
{\it Proof.}
    Put $P_0(\theta)=\prod_{a\in Z}\big(1-\cos(\theta-a)\big)^{N_0}$. Since $1-\cos(\theta-a)=2\sin^2((\theta-a)/2)$ has a zero of order $2$ at $a$, $P_0$ has order $2N_0$ at each point of $Z$ and $P_0(\theta_*)\neq0$. We look for $P=P_0\cdot Q(\sin(\theta-\theta_*))$ with a real polynomial $Q$ of degree at most $d$, so that the derivatives of $P$ satisfy \eqref{2026-11-29-eq1}. By the Leibniz rule, for every $0 \leq k \leq d$, we want
    \begin{equation*}
           \mathbf{c}_k = P^{(k)}(\theta_*)
            =
            \sum_{j=0}^k\binom{k}{j}
            P_0^{(k-j)}(\theta)
            D^j_\theta Q(\sin(\theta-\theta_*))
            \bigg|_{\theta=\theta_*}.
        \end{equation*}
        That is,
        \begin{equation*}
            \mathbf{c}
    =
    \begin{pmatrix} 
    P_0(\theta_*) & 0 & \cdots & 0 \\ 
    P_0'(\theta_*) & P_0(\theta_*) & \cdots & 0 \\ 
    P_0''(\theta_*) & 2P_0'(\theta_*) & \cdots & 0 \\ 
    \vdots & \vdots & \ddots & \vdots \\ 
    P_0^{(d)}(\theta_*) & dP_0^{(d-1)}(\theta_*) & \cdots & P_0(\theta_*) 
    \end{pmatrix}
    \begin{pmatrix} Q(0) \\ D_\theta Q(\sin(\theta-\theta_*))\big|_{\theta=\theta_*} \\ D_\theta^2 Q(\sin(\theta-\theta_*))\big|_{\theta=\theta_*} \\ \vdots \\ D_\theta^d Q(\sin(\theta-\theta_*))\big|_{\theta=\theta_*} \end{pmatrix}.
    \end{equation*}
    The matrix is triangular with all diagonal entries nonzero, hence it is invertible. Multiplying both sides of the equation, by its inverse,  gives the prescribed values for $D_\theta^k Q(\sin(\theta-\theta_*))|_{\theta=\theta_*}$, $k=0,\ldots, d$. Writing $Q(x) = \sum_{l=0}^d q_l x^l$, we have 
    \begin{align}
    \label{2026-12-07-Dt}
    D_\theta^k Q(\sin(\theta-\theta_*)) = \sum_{l=0}^d q_l D^k_\theta \sin^l(\theta-\theta_*), \,\, \mbox{ for $k=0,\ldots, d$}. 
    \end{align}
    It suffices to show that the vectors 
    \begin{align*}
%    \label{2026-12-07-vect}
        \big(\sin^l(\theta-\theta_*)|_{\theta=\theta_*}, D_\theta \sin^l(\theta-\theta_*)|_{\theta=\theta_*}, \ldots, D_\theta^d \sin^l(\theta-\theta_*)|_{\theta=\theta_*} \big)^T, \; l = 0, \ldots, d
    \end{align*}
    span $\R^{d+1}$, so that we can choose $q_0, \ldots, q_d$ so that \eqref{2026-12-07-Dt} holds.
    
    Since $\sin(\theta-\theta_*)=(\theta-\theta_*)+O((\theta-\theta_*)^3)$, the function $\sin^l(\theta-\theta_*)$ has a zero of order exactly $l$ at $\theta_*$. Therefore the first $l$ entries of the above vector are zero, and the $(l+1)$-th entry is always nonzero. This shows that they are linear independent, hence they form a basis. This proves the claim. \hfill \qed

    The claim shows that $(R^\theta_jP)(\theta_*)\neq0$, so $R^\theta_jP\not\equiv0$, for every $j$. Since $R^\theta_jg_\eta=R^\theta_jg+\eta R^\theta_jP$, for each $j$ there is at most one $\eta$ with $R^\theta_jg_\eta\equiv0$. This gives (\ref{2026-11-26-lem-perturbation-item2}) for all but at most $M+1$ values of $\eta$. 

    For (\ref{2026-11-26-lem-perturbation-item1}), let $a\in Z$ be a zero of order $m$ of $g$. Then $m\leq d<2N_0$ by Lemma~\ref{2026-11-26-lem-zerosofg}(\ref{2026-11-26-lem-zerosofg-item2}). Near $a$ we can write $g(\theta)=(\theta-a)^m\Tilde g(\theta)$ and, using \eqref{2026-11-29-eq1}, we write $P(\theta)=(\theta-a)^{2N_0}\Tilde{P}$ with real analytic functions $\Tilde{g}$ and $\Tilde{P}$, so that $\Tilde{g}(a)\neq0$, and
    \begin{equation*}
        g_\eta(\theta)=(\theta-a)^m\big(\Tilde{g}(\theta)+\eta(\theta-a)^{2N_0-m} \Tilde{P}(\theta)\big).
    \end{equation*}
    On a small closed interval $I_a$ around $a$, $\abs{\Tilde{g}}$ has a positive lower bound, so the expression in the parenthesis has no zero on $I_a$ if $\abs\eta$ is small. Then $a$ is the only zero of $g_\eta$ in $I_a$ and it has order $m$. Outside the finite union of the intervals $I_a$, $a \in Z$, $\abs g$ has a positive positive lower bound within one  period, so $g_\eta\neq0$ there if $\abs\eta$ is small.

    For (\ref{2026-11-26-lem-perturbation-item3}), recall from \eqref{2026-11-26-eq8} that $\Tilde{\mathcal{B}}^\theta g=R^\theta_0g+iC^\theta R^\theta_1g$ and $\Tilde{\mathcal{B}}^\theta P = R^\theta_0P+iC^\theta R^\theta_1P$. By \eqref{2026-11-06-eq2}, $\Tilde{\mathcal{B}}^\theta g$ has no zeros on $\R$, because $\mathcal BU$ has none on the unit circle. So $|\Tilde{\mathcal{B}}^\theta g|\geq c$ on $\R$ for some $c>0$. If $\abs\eta\max \{ |\Tilde{\mathcal{B}}^\theta P(\theta)| : \theta \in [0, 2\pi)\} <c$, then $|(\Tilde{\mathcal{B}}^\theta g+\eta\Tilde{\mathcal{B}}^\theta P)-\Tilde{\mathcal{B}}^\theta g|<c \le |\Tilde{\mathcal{B}}^\theta g|$, so $\Tilde{\mathcal{B}}^\theta g+\eta \Tilde{\mathcal{B}}^\theta P$ has no zeros. An application of Lemma~\ref{2026-11-26-lem-windrules}(\ref{2026-11-26-lem-windrules-item4}) gives (\ref{2026-11-26-lem-perturbation-item3}).
\end{proof}

\subsection{Going down the chain}
In this subsection, we assume that $R_0^\theta$ and $R_1^\theta$ produce a complete chain. We apply the comparison lemma to $g_\eta$, described in Lemma~\ref{2026-11-26-lem-perturbation}. For the argument in this subsection, we use the following properties of $g_\eta$:
    \begin{enumerate}[label=(\roman*), ref=\roman*]
        \item \label{2026-11-26-prop-chain-a} $R^\theta_jg_\eta\not\equiv0$ for $0\leq j\leq d$;
        \item \label{2026-11-26-prop-chain-b} every zero of $g_\eta$ has order at most $d$;
        \item \label{2026-11-26-prop-chain-c} $R^\theta_0g_\eta$ and $R^\theta_1g_\eta$ have no common zeros.
    \end{enumerate}
Property (i) is Lemma~\ref{2026-11-26-lem-perturbation}\eqref{2026-11-26-lem-perturbation-item2}. Property (ii) follows from 
Lemma~\ref{2026-11-26-lem-zerosofg}\eqref{2026-11-26-lem-zerosofg-item2} together with Lemma~\ref{2026-11-26-lem-perturbation}\eqref{2026-11-26-lem-perturbation-item1}. Finally, property (iii) follows from Lemma~\ref{2026-11-26-lem-perturbation}\eqref{2026-11-26-lem-perturbation-item3} together with the fact that $C^\theta> 0$ on $\R$, see \eqref{2026-12-04-C}.

\begin{proposition}
\label{2026-11-26-prop-chain}
    \begin{equation*}
      \operatorname{wind}(\Tilde{\mathcal{B}}^\theta g_\eta) = \operatorname{wind}\big(R^\theta_0g_\eta+iC^\theta R^\theta_1g_\eta\big)\geq\frac12\sum_{a\in[0,2\pi)}\ord_ag_\eta.
    \end{equation*}
    When $d=1$, the formula becomes an equality.
\end{proposition}

\begin{proof}
    The functions $R^\theta_jg_\eta$ are real, real analytic and $2\pi$-periodic, $R^\theta_dg_\eta=g_\eta$ and $R^\theta_{d-1}g_\eta=g'_\eta+\alpha^\theta_dg_\eta$. Applying the identity of Theorem~\ref{2026-11-26-cor-thetachain} to $g_\eta$ we get
    \begin{equation*}
%        \label{2026-11-26-eq-chainG}
        R^\theta_{j-1}g_\eta=D_\theta R^\theta_j g_\eta+\alpha^\theta_j R^\theta_jg_\eta-r^\theta_j R^\theta_{j+1}g_\eta,\qquad1\leq j\leq d-1.
    \end{equation*}
    For $1\leq j\leq d-1$ we apply Lemma~\ref{2026-11-26-lem-comparison} to $(u,v,w)=(R^\theta_{j-1}g_\eta,R^\theta_jg_\eta,R^\theta_{j+1}g_\eta)$, with $\alpha=\alpha^\theta_j$ and $r=r^\theta_j>0$ repeatedly. Starting from $j = 1$, we get
    \begin{align}
    \label{2026-11-26-eq-sumcomparison}
        &\mathcal W(R^\theta_0g_\eta,R^\theta_1g_\eta)\geq\mathcal W(R^\theta_{d-1}g_\eta,R^\theta_dg_\eta)+\sum_{j=1}^{d-1}N_j 
        = \mathcal W(g_\eta'+\alpha^\theta_d g_\eta, g_\eta) +\sum_{j=1}^{d-1}N_j,
    \end{align}    
where
$$
N_j\Def \big | \{a\in[0,2\pi):\ R^\theta_jg_\eta(a)=0,\ \ord_a R^\theta_{j+1}g_\eta \geq\ord_a R^\theta_jg_\eta\} \big |.
$$

    Let $a$ be a zero of $g_\eta$, of order $m \leq d$. For any $e<m$, it follows that that a monic operator $D_\theta^e+\sum_{l<e}c_l(\theta)D_\theta^l$, with coefficients in $\mathcal{C}$, maps $g_\eta$ to a function of order exactly $m-e$ at $a$. (Indeed, the term $D_\theta^e g_\eta$ has order exactly $m-e$ at $a$, and each term $c_l D_\theta^l g_\eta$ has order at least $m-l>m-e$.) Applying this to the operators $R^\theta_j$, of degree $d-j$, we find that for $d-m+1\leq j\leq d-1$, we have
    \begin{equation*}
        \ord_a  R^\theta_j g_\eta =m-(d-j)\geq1\qquad\text{and}\qquad\ord_a R^\theta_{j+1} g_\eta =\ord_a R^\theta_j g_\eta +1.
    \end{equation*}
    So $a$ is counted once in $N_j$, for $m-1$ indices $j$, hence
    \begin{equation*}
        \sum_{j=1}^{d-1}N_j\geq\sum_{\substack{a \in [0, 2\pi) \\ g_\eta(a) = 0}}\big(\ord_a g_\eta -1\big).
    \end{equation*}

    Next we compute $\mathcal W(g_\eta'+\alpha^\theta_d g_\eta, g_\eta)$. By the definition of  $\mathcal W$, see \eqref{2026-12-07-W}, and the comment after it, only the zeros of $g_\eta$ contribute. At a zero $a$ of order $m$, write $g_\eta(\theta)=c(\theta-a)^m+O((\theta-a)^{m+1})$ with $c\neq0$. Then
    \begin{equation*}
        g_\eta'(\theta)+\alpha^\theta_d(\theta) g_\eta(\theta)=mc(\theta-a)^{m-1}+ \alpha^\theta_d(\theta)c(\theta-a)^m +O((\theta-a)^m),
    \end{equation*}
    so $\ord_a (g_\eta'+\alpha^\theta_d g_\eta) =m-1<m = \ord_a g_\eta$. Since
    \begin{equation*}
        (g_\eta'+\alpha^\theta_d g_\eta)( g_\eta) =mc^2(\theta-a)^{2m-1}+O((\theta-a)^{2m}),
    \end{equation*}
    we have $J_a((g_\eta'+\alpha^\theta_d g_\eta)(g_\eta))=1$ by \eqref{2026-11-26-eq-halfjump}. Therefore $e_a(g_\eta'+\alpha^\theta_d g_\eta, g_\eta)=1-(m-1)=2-m$, and
    \begin{equation}
        \label{2026-11-30-eq3}
        \mathcal W(g_\eta'+\alpha^\theta_d g_\eta, g_\eta)=\frac12\sum_{\substack{a \in [0, 2\pi) \\ g_\eta(a) = 0}}\big(2-\ord_a g_\eta \big).
    \end{equation}
    Combining this with \eqref{2026-11-26-eq-sumcomparison} we obtain
    \begin{equation*}
        \mathcal W(R^\theta_{0} g_\eta, R^\theta_{1} g_\eta)\geq\frac12\sum_{\substack{a \in [0, 2\pi) \\ g_\eta(a) = 0}} \big(2-\ord_a g_\eta\big)+\sum_{\substack{a \in [0, 2\pi) \\ g_\eta(a) = 0}} \big(\ord_a g_\eta -1\big)=\frac12\sum_{\substack{a \in [0, 2\pi) \\ g_\eta(a) = 0}}\ord_a g_\eta.
    \end{equation*}
    Finally, $\mathcal W(R^\theta_{0} g_\eta, R^\theta_{1} g_\eta)=\mathcal W(R^\theta_{0} g_\eta,C^\theta R^\theta_{1} g_\eta)$ by Lemma~\ref{2026-11-26-lem-Wprops}(\ref{2026-11-26-lem-Wprops-item1}), and since $R^\theta_{0} g_\eta$ and $C^\theta R^\theta_{1} g_\eta$ have no common zeros by (\ref{2026-11-26-prop-chain-c}), it follows that $\mathcal W(R^\theta_{0} g_\eta,C^\theta  R^\theta_{1} g_\eta)=\operatorname{wind}(R^\theta_{0} g_\eta+iC^\theta R^\theta_{1} g_\eta)$.
    This proves the inequality.

    When $d = 1$, the zeros of $g$ must have order $1$. Thus \eqref{2026-11-30-eq3} becomes
    \begin{equation*}
        \mathcal W(g_\eta'+\alpha^\theta_d g_\eta, g_\eta) =\frac12\sum_{\substack{a \in [0, 2\pi) \\ g_\eta(a) = 0}}\ord_a g_\eta.
    \end{equation*}
    Hence it follows that the inequality becomes an equality when $d = 1$.
\end{proof}

\subsection{\texorpdfstring{Conclusion}{Proof of the main theorem}}
\label{subsection-conclusion}
\begin{proof}[Proof of Theorem~\ref{MAIN THEOREM}]
    Combining the results in this section, we get
\begin{align*}
    \operatorname{ind}(\mathcal BU)&=-d+\operatorname{wind}\big(R^\theta_0g+iC^\theta R^\theta_1g\big) &  \text{\eqref{2026-11-26-eq-start}} \\
    &=-d+\operatorname{wind}\big(R^\theta_0g_\eta+iC^\theta R^\theta_1g_\eta\big) & \text{Lemma~\ref{2026-11-26-lem-perturbation}(\ref{2026-11-26-lem-perturbation-item3})}\\
    &\geq-d+\frac12\sum_{a\in[0,2\pi)}\ord_ag_\eta & \text{Proposition~\ref{2026-11-26-prop-chain}} 
    \\
    &=-d+\frac12\sum_{a\in[0,2\pi)}\ord_ag & \text{ Lemma~\ref{2026-11-26-lem-perturbation}(\ref{2026-11-26-lem-perturbation-item1})}\\
    &=b(U)-d. & \text{Lemma~\ref{2026-11-26-lem-zerosofg}(\ref{2026-11-26-lem-zerosofg-item1})}
\end{align*}
This proves Theorem~\ref{MAIN THEOREM}.
\end{proof}

\begin{proof}[Proof of Theorem~\ref{2026-12-09-thm1}.]
     If $n<d$ then $\mathcal BU(x,y)\equiv0$. 
     
     Consider the case $d\leq n\leq 2d-1$. Since $\mathcal{B}U(x,y)$ is a homogeneous polynomial of degree $n-d$, we can write is as $\mathcal{B}U(x,y) = \sum_{j=0}^{n-d} a_j x^j y^{n-d-j}$. By substituting $x = (z + \bar{z})/2$ and $y = (z - \bar{z})/(2i)$ and expanding, $\mathcal{B}U(z,\bar{z}) = \sum_{j=0}^{n-d} b_j z^j \bar z^{n-d-j}$ for some coefficients $b_j$. Therefore,
     \begin{align*}
         \operatorname{ind} \mathcal{B}U &= \operatorname{wind} \Big(\sum_{j=0}^{n-d} b_j e^{ij\theta} e^{-i(n-d-j) \theta} \Big) 
         = \operatorname{wind} \Big( e^{-i(n-d) \theta} \sum_{j=0}^{n-d} b_j e^{i2j\theta}\Big) \\
         &= \operatorname{wind} e^{-i(n-d) \theta} + \operatorname{wind}  \Big( \sum_{j=0}^{n-d} b_j e^{i2j\theta} \Big) \\
        &= -(n-d) + \operatorname{wind} \Big( \sum_{j=0}^{n-d} b_j e^{i2j\theta} \Big).
     \end{align*}
    By the argument principle, $\operatorname{wind} ( \sum_{j=0}^{n-d} b_j e^{i2j\theta} ) = \operatorname{wind} ( \sum_{j=0}^{n-d} b_j z^{2j})$
    is the number of zeros of $\sum_{j=0}^{n-d} b_j z^{2j}$ in the unit disk, which is nonnegative. By assumption, $n-d \leq d-1$. Therefore
    \begin{equation*}
         \operatorname{ind} \mathcal{B}U \geq 1-d > -d.
    \end{equation*}
    
    Finally, the case $n \geq 2d-1$ follows from Theorem~\ref{MAIN THEOREM}.
\end{proof}

 For $d=1$ the proof of Theorem~\ref{MAIN THEOREM}, using Proposition~\ref{2026-11-26-prop-chain}, gives equality:
    \begin{equation*}
        \operatorname{ind}\big((\partial_z + \beta \partial_{\overline{z}})U\big)=b(U)-1, \; \abs{\beta} < 1.
    \end{equation*}
    %Indeed, then $R^\theta_0=D_\theta+\alpha^\theta_1$ and $R^\theta_1=1$, all zeros of $g$ are simple by Lemma~\ref{2026-11-26-lem-zerosofg}(\ref{2026-11-26-lem-zerosofg-item2}), and Lemma~\ref{2026-11-26-lem-cauchyindex} gives $\operatorname{wind}(g'+\alpha^\theta_1g+iC^\theta g)=\frac12\sum_{g(a)=0}J_a(g'g)=\frac12\cdot2b(U)$.

    %(ii) For $d\geq2$ the inequality can be strict, since Lemma~\ref{2026-11-26-lem-comparison} may give a gain at zeros of the functions $R^\theta_jg$ which are not zeros of $g$.

%    (ii) The proof of Theorem~\ref{MAIN THEOREM} in this section works more generally.
%    Let $g$ be a real analytic and $2\pi$-periodic function on $\R$ and let
%     $U(r, \theta) := r^n g(\theta)$, $r > 0$. If $\mathcal{B}U$ has no zeros on the unit circle, then
%    \begin{equation*}
%       \operatorname{ind}  \mathcal{B}U \geq \frac12\sum_{a\in[0,2\pi)}\ord_ag -d.
%    \end{equation*}
    %(iii) The assumption $n \geq 2d-1$ in Theorem~\ref{MAIN THEOREM} is necessary for our argument, since otherwise the constant $K_j$ in Lemma~\ref{2026-11-29-lem1} can be zero, and a complete euclidean chain cannot be produced from $R_0$ and $R_1$. We conjecture that this assumption can be dropped.

\bibliographystyle{alpha}

\end{document}